\documentclass[11pt,a4paper]{amsart}
\usepackage[margin=1in,headheight=22pt]{geometry}
\usepackage{amsmath,amssymb,amsthm,mathtools,mathrsfs}
\usepackage{bm}
\usepackage{hyperref}
\usepackage{microtype}
\usepackage{enumitem}
\usepackage{comment}
\usepackage{tikz-cd}
\usepackage{array}
\usepackage{booktabs}
\usepackage{color}
\usepackage{url}
\usepackage{cite}
\allowdisplaybreaks[4]

\hypersetup{
	colorlinks=true,
	linkcolor=blue,
	citecolor=blue,
	urlcolor=blue
}
\theoremstyle{plain}
\newtheorem{theorem}{Theorem}[section]
\newtheorem{lemma}[theorem]{Lemma}
\newtheorem{prop}[theorem]{Proposition}

\newtheorem{rmk}[theorem]{Remark}

\numberwithin{equation}{section}

\newcommand{\R}{\mathbb R}

 \newcommand{\dev}{\operatorname{dev}}
\renewcommand{\div}{\mathrm{div}}

\DeclareMathOperator{\supp}{supp}

\DeclareRobustCommand{\shorttitlebox}{%
  \parbox[b]{0.85\textwidth}{\centering\scriptsize
    NON-EXISTENCE  SOLUTIONS 
    FOR THE 
    COMPRESSIBLE NAVIER-STOKES EQUATIONS}%
}
\title[\shorttitlebox]{Non-existence of Classical Solutions in
Inhomogeneous Sobolev Spaces for the Compressible Navier-Stokes Equations}

\author{Lili Du}
\address{College of Mathematics, Sichuan University, Chengdu 610064, P.\,R. China}
\email{dulili@scu.edu.cn}

\author{Jiaxu Li}
\address{School of Mathematical Sciences, Shenzhen University, Shenzhen 518061, P.\,R. China}
\email{jiaxvlee@szu.edu.cn}

\author{Boqiang L\"u}
\address{School of Mathematics and Computer Sciences \& Institute of Mathematics and Interdisciplinary Sciences, Nanchang University, Nanchang 330031,  P.\,R. China}
\email{lvbq86@ncu.edu.cn}

\begin{document}

\begin{abstract}   
We establish the non-existence of classical solutions in the inhomogeneous Sobolev class for the compressible Navier-Stokes system when the initial density has compact support. For both isentropic and non-heat-conducting flow,   
we construct smooth non-symmetric initial data and prove that such data admits no solution in
\[
\rho,u\in C([0,T];H^m(\R^n)),\qquad u\in C^1([0,T];H^1(\R^n)),\qquad m\ge 4,
\]
on \([0,T]\) for any \(T>0\); the temperature $\theta\in C([0,T];H^m(\R^n))$   for the full system. The data can be chosen with arbitrarily small physical energy, showing that the obstruction is not due to large initial data. 

In the present work, there is no symmetry requirement on the initial data in high dimensions, which refines the one-dimensional 
non-existence results of Li–Wang–Xin (Arch. Ration. Mech. Anal., 2019), and therefore gives a completely negative answer to the long-standing problem in the theory of compressible Navier–Stokese quations from Xin (Comm. Pure Appl. Math., 1998): whether an inhomogeneous Sobolev space is a suitable solution class for initial density with compact support, which is a long-standing problem in the theory of compressible Navier–Stokes equations. The gas domain is an arbitrary bounded smooth simply connected set, which complements the case in Merle–Raphaël–Rodnianski–Szeftel (Ann. of Math., 2022) where the density can only have a far-field vacuum. 
In particular,  the $L^2$-integrability obstruction occurs at the initial time rather than at a positive blow-up time, and the initial entropy is only required to be constant at the initial time for the full system. 

The key idea is to combine the exterior Lamé equation with moment constraints, while using the disappearance of viscous dissipation in vacuum for the full system. These results clarify that the inhomogeneous Sobolev class is not a natural well-posedness framework for the problem with compactly supported initial density, and that the small physical energy still cannot guarantee the local solvability in the inhomogeneous class. Moreover, for the local existence theories, we also identify the precise gap between homogeneous Sobolev space and inhomogeneous one. 
\end{abstract}
	\maketitle
	\setcounter{tocdepth}{2}
	\tableofcontents
	
\noindent\textbf{Keywords.} Compressible Navier-Stokes equations;
vacuum; compact density; asymmetric flow; classical solutions;
inhomogeneous Sobolev spaces.

\section{Introduction}\label{sec:intro}

\subsection{Compressible Navier-Stokes systems and a long standing problem}
The well-posedness of solutions with finite energy to the compressible
Navier–Stokes equations subject to arbitrarily large and smooth initial data is a challenging problem, which has been studied intensively in  \cite{JN,JS,AT,SS,MN} (without vacuum state),  \cite{CCK,CK,LL,HLX,H1,H2,L,F,LX1,HPZ,LZ} (with vacuum state) and the references therein. 
%
Here, we briefly focus on some research progress in the case involving vacuum state which  are more related with our problem. For the isentropic system, Cho-Choe-Kim \cite{CCK} (see also \cite{CK}) proved local existence and uniqueness of strong solutions for isentropic viscous fluids under a compatibility condition that allows open vacuum regions.
Li-Liang \cite{LL} obtained local
classical solutions in weighted spaces for the 2D Cauchy problem with initial vacuum, in which energy estimates concern homogeneous or density-weighted norms. Recently, Huang-Li-Xin \cite{HLX} and Li-Xin \cite{LX1} established the  global classical solution to the 3D and 2D isentropic system with small initial physical energy. Their theorem allows large oscillations and vacuum, including compact initial density.  
It should be noted that  the velocity class uses homogeneous derivatives and allows velocities outside unweighted $L^2$ at positive times in the papers mentioned above. 

For the blow-up theory, Xin \cite{Xin98} first proved finite-time breakdown of smooth solutions in an inhomogeneous regularity class for the full system without heat conduction and with compactly supported initial density. Xin-Yan \cite{XY} then replaced global compact support by an isolated mass group, a region of positive
mass surrounded by vacuum. They removed the global finite-energy restriction and allowed either vacuum or far-field nonvacuum states. These results give finite upper bounds on the lifespan of smooth solutions in their respective regularity classes. 
Jiu-Wang-Xin \cite{JWX} obtained further
blow-up criteria for constant and degenerate viscosities under moment,
decay, and initial data assumptions, including settings where the
density has noncompact support. More recently, Merle-Rapha\"el-Rodnianski-Szeftel \cite{Merle2022} accomplished impressive work, in which they established the theory of finite-time blowup for smooth spherically symmetric positive initial density. Shao-Wei-Wang-Zhang \cite{SWWZ} then generalized the breakthrough work to monatomic gases $(\gamma=5/3)$.

Xin's pioneering work \cite{Xin98}  has attracted widespread attention, but for a long time, the following fundamental problem leave open: 
\begin{equation}
 \text{
can we establish the local existence theory in inhomogeneous Sobolev Spaces?} \tag*{(Q*)}
\end{equation} 
Aiming at this goal, 
Li-Wang-Xin \cite{LWX}  proved non-existence classical solutions from the initial time for the one-dimensional isentropic and zero heat-conducting  full systems under additional conditions near the
vacuum boundary, and for  the heat-conducting full
system in arbitrary dimension under a finite-entropy assumption. 
Later, Wu-Yao-Zhang \cite{WYZ} proved non-existence of strong solutions for 2D symmetric small-energy data. Therefore, it's important to investigate the problem (Q$^\ast$) in general case.
Thus, the purpose of this paper is to provide a negative answer to the problem (Q$^\ast$) for both systems  in the following setting:
\begin{itemize}
    \item 
  The general non-symmetric initial data with compactly supported density in two and three dimensions;
  
    \item The initial physical energy can be arbitrarily small, which reveals that  the main reason for the non-existence of solutions in the inhomogeneous class is not the small physical energy;

\item The initial gas domain is an arbitrary bounded smooth simply connected set, which complements the case in Merle–Raphaël–Rodnianski–Szeftel \cite{Merle2022} where the density can only have a far-field vacuum. 
\end{itemize}



In our analysis, we construct specific families of the initial data admitting no classical solution in inhomogeneous class on any interval $[0, T]$  with $T > 0$. For the isentropic system, we can prescribe both the profile and the \emph{gas domain} in the admissible class. In three dimensions, the exterior resultant persists into positive time for a homogeneous solution. In two dimensions, the obstruction arises from the initial acceleration and its global \(H^1\) regularity. For the full system, we employ a particular flat density profile on each admissible domain, together with the vanishing of viscous dissipation in vacuum, to rule out the initial acceleration in the same space.

\subsection{Vacuum problems and inhomogeneous solution classes
}\label{sec:equations}

The motion of a compressible, viscous Newtonian polytropic fluid without heat conduction on $\R^n$, for $n=2$ or $3$, is governed by the full compressible Navier-Stokes system
\begin{equation}\label{11}
 \begin{cases}
 \rho_t+\div(\rho\,u)=0,\\
 (\rho\,u)_t+\div(\rho\,u\otimes u)+\nabla P=\div\mathbb S,\\
 (\rho\mathcal E)_t+\div(\rho\mathcal E u+Pu)=\div(\mathbb S u),
 \end{cases}
\end{equation}
where $t\geq0$ is time and $x\in\R^n$ is the spatial coordinate. The unknowns $\rho$, $u$, $e$, $P$, and $\theta$ are the density, the $n$-component velocity, the specific internal energy, the pressure, and the absolute temperature, respectively. The viscous stress tensor and the specific total energy are
\[
 \mathbb S=2\mu D(u)+\lambda(\div u)I,\qquad
 D(u)=\tfrac12(\nabla u+\nabla u^{\mathsf T}),\qquad
 \mathcal E=e+\tfrac12|u|^2.
\]
The tensor $D(u)$ is the symmetric velocity gradient and $I$ is the identity matrix. The constant viscosities satisfy
\begin{equation}\label{eq:parameters}
 \mu>0,\qquad 2\mu+n\lambda\geq0.
\end{equation}
For an ideal polytropic gas, $\gamma>1$ is the adiabatic
exponent and $R>0$ is the gas constant. The state equations are
\begin{equation}\label{f:eq:gas}
 P=(\gamma-1)\rho e=R\rho\theta,\qquad
 e=c_v\theta,\qquad c_v=\frac{R}{\gamma-1}.
\end{equation}
%
Note that for the classical solutions, the system \eqref{11} becomes
\begin{equation}\label{eq:full}
 \begin{cases}
 \rho_t+\div(\rho\,u)=0,\\
 \rho(u_t+u\cdot\nabla u)+L u+\nabla P=0,\\
 c_v\rho(\theta_t+u\cdot\nabla\theta)
       =-P\div u+\Phi(u).
 \end{cases}
\end{equation}
where the Lam\'e operator is
\begin{equation}\label{eq:lame}
 L v:=-\mu\Delta v-(\lambda+\mu)\nabla\div v,
\end{equation}
and 
\begin{align} \label{f:eq:diss}
 \Phi(v)&=2\mu|D(v)|^2+\lambda(\div v)^2\nonumber\\
 &=2\mu|\dev D(v)|^2+
        \left(\lambda+\frac{2\mu}{n}\right)(\div v)^2\ge0,
\end{align}
with
\begin{equation}
    \dev D(v)=D(v)-\tfrac{1}{n}(\div v)I.\nonumber
\end{equation}
The continuous initial fields $\rho_0$, $u_0$, and $\theta_0$
determine the initial density, momentum, and density-weighted
temperature on $\R^n$ as follows
\begin{equation}\label{initial_full}
 (\rho,\rho\,u,\rho\theta)(x,0)
 =(\rho_0,\rho_0u_0,\rho_0\theta_0)(x),\qquad x\in\R^n.
\end{equation}
Here, $\theta_0$ is nonnegative and is nonzero
somewhere in $\Omega$.  
We consider a compactly supported initial density that is positive
in a bounded open set $\Omega\subset\R^n$ with smooth boundary,
\begin{equation}\label{compact} \supp_x\rho_0=\overline\Omega,\qquad \rho_0(x)>0\quad(x\in\Omega).
\end{equation}
The solution classes below prescribe the initial fields themselves, including their values in vacuum.


We also consider the isentropic system, in which
the mass and momentum equations are closed by a pressure law
depending only on the density.
\begin{equation}\label{eq:CNS}
 \begin{cases}
 \rho_t+\div(\rho\,u)=0,\\
 \rho(u_t+u\cdot\nabla u)+L u+\nabla P=0.
 \end{cases}
\end{equation}
The pressure satisfies the $\gamma$-law:
\begin{equation}\label{h2}
 P=A\rho^\gamma,\qquad A>0,\quad \gamma>1,
\end{equation}
where both $A$ and $\gamma$ are constants.
The initial density and momentum are
\begin{equation}\label{initial_isentropic}
 (\rho,\rho\,u)(x,0)=(\rho_0,\rho_0u_0)(x),\qquad x\in\R^n.
\end{equation}
while the initial density again satisfies \eqref{compact}.

In both isentropic and  non-heat-conducting  flow, the density is nonnegative. We call the set $\{\rho>0\}$ the \emph{gas domain}, and the set $\{\rho=0\}$ the \emph{vacuum region}. 
Let $\vec{n}$ be the outward unit normal, and we denote $\text{Tr}$ for boundary traces.  
Let $\Omega\subset\R^n$ be a bounded simply connected domain with $C^\infty$ boundary and $E=\R^n\setminus\overline\Omega$ be its exterior, 
we first introduce the admissible profile, which is crucial for our subsequent analysis. An admissible profile is positive in the \emph{gas domain} and vanishes in the \emph{vacuum region}, as follows:
\begin{equation}\label{eq:profile}
 \sigma>0\ \text{in }\Omega,\qquad \sigma=0\ \text{in}\ \Omega^c,
 \qquad \sigma,\,\sqrt \sigma,\, \sigma^\gamma \in C_c^\infty(\R^n).
\end{equation}
We will give an example on each admissible domain in section~\ref{sec:profiles}.
Constructions in the isentropic case depend on such a profile $\sigma$.

Next, we define the solution class. For the isentropic system, the inhomogeneous solution class is defined by
\begin{equation}\label{eq:inhom}
 \rho,u\in C([0,T];H^m(\R^n)),\qquad
 u\in C^1([0,T];H^1(\R^n)),\qquad m\ge4.
\end{equation}
For the full Navier-Stokes system, the temperature also requires 
\begin{equation}
 \theta \in C([0,T];H^m(\R^n)),\qquad m\ge4.
\end{equation}

In the next two subsections, we will introduce our main results concerning the non-existence of inhomogeneous solutions class for the 2D and 3D isentropic systems, and for 
the high-dimensional full Navier-Stokes system without heat conduction.

\subsection{Main results for the isentropic system
}

Fix a nonzero vector $b\in\R^n$ and take $\varepsilon>0$ sufficiently
small, we will construct an initial velocity and a compatibility field with
the regularity, identities, and bounds as follows
\begin{equation}\label{eq:main-data}
 \begin{gathered}
 u_{0,\varepsilon}\in H^k,\qquad
 g_\varepsilon\in C_c^\infty(\R^n;\R^n),\\
 \rho_{0,\varepsilon}=\varepsilon \sigma,\qquad
 P_{0,\varepsilon}=A\varepsilon^\gamma \sigma^\gamma,\\
 L u_{0,\varepsilon}+\nabla P_{0,\varepsilon}
       =-\rho_{0,\varepsilon}g_\varepsilon,\qquad
 g_\varepsilon=b\ \hbox{near }\partial\Omega,\\
 \|u_{0,\varepsilon}\|_{H^k}
       \le C_k(\varepsilon+\varepsilon^\gamma)\quad(\forall\,k\ge0).
 \end{gathered}
\end{equation}
The momentum equation implies the usual weighted compatibility
condition. The constants $C_k$ are uniform for small $\varepsilon$
and may depend on the profile, domain, and fixed parameters.

The main results in this paper can be stated as follows:
\begin{theorem}[3D isentropic flow]\label{thm:main3}
Fix an admissible profile $\sigma$ and a nonzero vector $b\in\R^3$.
There exist families of initial data $(\rho_{0,\varepsilon},u_{0,\varepsilon})$ satisfying \eqref{eq:main-data}.
For any such family and all sufficiently small $\varepsilon>0$, the three-dimensional isentropic
system \eqref{eq:CNS}--\eqref{initial_isentropic} admits no solution in the class \eqref{eq:inhom}
on any interval $[0,T]$ with $T>0$. For the same data, the local classical solution
of Cho--Kim \cite{CK} in homogeneous Sobolev spaces satisfies, for some $t_\varepsilon>0$,
\begin{equation}\label{eq:main-loss}
 u(x,t)\notin L^2(\R^3),\qquad0<t<t_\varepsilon.
\end{equation}
For some $T>0$, this solution belongs to the class
\begin{equation}\label{eq:CKclass}
  \begin{cases}
 \rho,  P\in C([0,T];H^3),\\
 u\in C([0,T]; D^1_0\cap D^3)\cap L^2(0,T; D^4),\\
 u_t\in L^\infty(0,T; D^1_0)\cap L^2(0,T; D^2),\\
 \sqrt\rho\,u_t\in L^\infty(0,T;L^2).
 \end{cases}
\end{equation}
Moreover, the initial physical energy tends to zero as $\varepsilon\rightarrow0$.
\end{theorem}

\begin{rmk}
Xin's pioneering work \cite{Xin98} showed that classical solutions in the inhomogeneous Sobolev class will blow up in finite time. However, for a long time, it was uncertain whether local existence of solutions can be established in the same class. Subsequent results \cite{LWX} provide only negative answers in the symmetric case. Theorem \ref{thm:main3} gives a completely negative answer to the general case, which clarifies that the inhomogeneous Sobolev class is not a natural well-posedness framework when the initial density has compact support.
\end{rmk}
\begin{rmk}
    In the breakthrough work Merle-Rapha\"el-Rodnianski-Szeftel \cite{Merle2022}, the spherically symmetric solutions satisfy 
    \[(\rho,u)\in C([0,T];H^m(\R^3)),\,\,\,\forall m\ge 0,\]
    with smooth spherically symmetric initial data
    \[(\rho_0,u_0)\in H^m(\R^3),\,\,\,\forall m\ge 0,\]
    and 
    \[\rho_0(x)>0,\,\,\, \forall x\in \R^3,\]
    which means the density $\rho$ can only have a far-field vacuum. Therefore, Theorem \ref{thm:main3} supplements the case where the initial density has compact support. Indeed, the results in Theorem \ref{thm:main3} and \cite{Merle2022} are consistent rather than contradictory. More precisely, the initial density $\rho_0$ in \cite{Merle2022} is positive on all of $\R^3$ and may vanish only at infinity, which yields that $\rho_0$  has no compact support and does not satisfy condition \eqref{compact}. Consequently, the exterior vacuum region and the exterior Lam\'e  boundary-trace obstruction used in Theorem \ref{thm:main3} are absent. Thus, Theorem \ref{thm:main3} does not rule out the solutions of \cite{Merle2022},  and the results in  \cite{Merle2022} do not contradict Theorem \ref{thm:main3}. The two results concern different regimes, with the essential distinction being whether the initial density is assumed to have compact support.
\end{rmk}

\begin{rmk}
    Since $\varepsilon>0$ in \eqref{eq:main-data} can be chosen arbitrarily small, the initial physical energy tends to zero as $\varepsilon\to 0$, showing that arbitrarily small physical energy alone does not yield local classical solutions in the inhomogeneous class \eqref{eq:inhom}. Unlike finite-time blow-up, this obstruction already arises at $t=0$. While the homogeneous theory \cite{CK} still provides a local classical solution, the boundary trace of its initial acceleration induces an exterior Lam\'e field with nonzero resultant, which rules out unweighted $L^2$ integrability in \eqref{eq:inhom}. In particular, the gap between the homogeneous and inhomogeneous Sobolev spaces appears immediately at the initial time. Indeed,  making the initial energy smaller   does not remove the gap, and the key point is the nonzero boundary resultant in the exterior vacuum region together with the $H^1$ regularity imposed on $u_t(\cdot,0)$.
\end{rmk}
\begin{rmk}
    The solution $u(x,t)$ constructed in Theorem \ref{thm:main3} not only $\notin L^2(\R^3)$, but also $\notin L^p(\R^3),\, 2\le p \le 3$. Therefore, Theorem \ref{thm:main3} further reveals that not only $L^2$ is not a suitable solution space, but also general $L^p$. It is also meaningful to investigate whether $p=3$ is a critical case, which will be left for the future.
\end{rmk}

\begin{theorem}[2D isentropic flow]\label{thm:main2}
Fix an admissible profile $\sigma$ and a nonzero vector $b\in\R^2$.
There exist families of initial data $(\rho_{0,\varepsilon},u_{0,\varepsilon})$ satisfying \eqref{eq:main-data}.
For any such family and all sufficiently small $\varepsilon>0$, the two-dimensional isentropic
system \eqref{eq:CNS}--\eqref{initial_isentropic} admits no solution in the class \eqref{eq:inhom}
on any interval $[0,T]$ with $T>0$. The same data satisfy the hypotheses of the local
existence theorem for classical solutions in weighted spaces due to Li-Liang \cite[Theorem~1.2]{LL}.
Moreover, the initial physical energy tends to zero as $\varepsilon\rightarrow0$.
\end{theorem}


\begin{rmk}
We compare the non-existance results in 2D and 3D in section \ref{dif}, which shows the time-weighted estimate alone does not provide a uniform bound for $\|\nabla u_t(\cdot,t)\|_{L^2(\R^2)}$ as $t\to 0^+$. The obstruction in Theorem~\ref{thm:main2} concerns the existence of an initial velocity derivative in $H^1(\R^2)$.
\end{rmk}

Theorem~\ref{thm:main3} gives positive-time loss of square integrability.
The conclusion of Theorem~\ref{thm:main2} concerns the existence of an
$H^1$ initial velocity derivative. Each theorem applies to a family
of constructed data with compactly supported density.

\subsection{Main result for the full system 
without heat conduction
}\label{1.5}

Let $d$ be the inward distance function of $\Omega$ near $\partial\Omega$, and extending  $d$ smoothly and positively through the rest of the
interior, it is clear  that the boundary gradient is the inward unit normal. Fix $a,\Theta>0$, $\varepsilon\ne0$, and
$b\in\R^n\setminus\{0\}$, we construct the initial data in $\Omega$
by the formulas below and extend them by zero outside:
\begin{equation}\label{f:eq:data}
 \rho_0=a e^{-1/d^2},\qquad
 u_0=\varepsilon d^6\rho_0 b,\qquad
 \theta_0=\Theta\rho_0^{\gamma-1}.
\end{equation}
It is easy to check that $(\rho_0,u_0,\theta_0)$  are smooth and compactly supported, and the density
and temperature are positive in $\Omega$. The entropy is initially constant in the \emph{gas domain} and has a finite constant extension to the
\emph{vacuum region}:
\[
 s_0=c_v\log\theta_0-R\log\rho_0+s_\ast
     =c_v\log\Theta+s_\ast,
\]
where $s_\ast\in\R$ is an arbitrary reference constant for the specific entropy. In addition, there are smooth functions $g_1$ and $g_2$ with compact support that satisfy the 
compatibility condition of the initial data:
\begin{equation}\label{f:eq:weighted}
 L u_0+\nabla p_0=\sqrt{\rho_0}g_1,\qquad
 P_0\div u_0-\Phi(u_0)=\sqrt{\rho_0}g_2.
\end{equation}

\begin{theorem}[Full system with zero heat conduction]\label{thm:mainfull}
The n-dimensional full compressible Navier–Stokes equations \eqref{f:eq:gas}–\eqref{initial_full} with zero heat conduction and the initial data $(\rho_0,u_0,\theta_0)$ satisfying \eqref{f:eq:data} has no solution $(\rho,u,\theta)$ with the following regularity:
\begin{equation}\label{f:eq:class}
 \rho,u,\theta\in C([0,T];H^m(\R^n)),\qquad
 u\in C^1([0,T];H^1(\R^n)),\qquad m\ge4,
\end{equation}
for any positive time T. Moreover, the initial physical energy tends to zero as $a\rightarrow0$.
\end{theorem}
\begin{rmk}
When the bulk viscosity vanishes, as Theorem~\ref{thm:mainfull} includes,
the exterior argument depends on the dimension. The prescribed density
is flat at the boundary, and the fixed nonzero vector $b$ makes the
velocity nonradial even on a ball with radial scalar profiles.
The residual identities \eqref{f:eq:weighted} verify weighted
compatibility of the initial data. The obstruction is to the stronger
requirement of an unweighted initial acceleration. The entropy
condition is imposed only at time zero.
\end{rmk}
\begin{rmk}
Both constructions on  isentropic flow and full systems produce smooth initial data of arbitrarily small physical energy that satisfy the weighted compatibility conditions, and in each case the momentum equation in $\Omega$ prescribes a boundary trace of $u_t(\cdot,0)$ on $\partial\Omega$ admitting no $H^1$ extension consistent with the vacuum equation. For isentropic flow, the exterior Lam\'e equation alone yields a contradiction for every admissible profile in \eqref{eq:profile}. For the full system, constant initial entropy in \eqref{f:eq:data} gives $P_0=R\Theta\rho_0^\gamma$, whereas the pressure equation 
carries the dissipative source $(\gamma-1)\Phi(u)$ and the temperature equation forces $\Phi(u)=0$ in the vacuum region. 
\end{rmk}
\subsection{Main ideas and organization of the proofs}
We now comment on the analysis of this paper. For the isentropic Navier-Stokes system,
the exterior Lam\'e field with constant translational boundary data has nonzero resultant force, which is
incompatible with velocity in $L^2$ in three dimensions. The homogeneous local theory
gives enough time regularity to take the weak limit of the acceleration
at time zero and integrate its resultant, which yields \eqref{eq:main-loss}.
In two dimensions, finite gradient energy permits constant exterior
velocities. An exterior solution has a constant circular mean, and this
mean is a bounded functional of its boundary trace. A global $H^1$
initial acceleration must have zero exterior mean. The moment
corrections give an initial velocity in $H^\infty$ whose acceleration has
nonzero exterior mean. As for the full Navier-Stokes system without heat conduction, the velocity satisfies the homogeneous Lam\'e equation in the \emph{vacuum region}, while the temperature equation also forces
zero viscous dissipation there. This imposes rigidity or conformality
on the exterior field and rules out a global $H^1$ acceleration with
the nonzero interior trace forced by \eqref{f:eq:data}.

The rest of the paper is organized as follows. Section \ref{sec:pre} contains some preliminary lemmas and useful inequalities. The main results Theorems \ref{thm:main3}, \ref{thm:main2}, \ref{thm:mainfull} will be proved in Sections  \ref{sec:three}-\ref{sec:full}. In Section \ref{sec:scope}, we make some comments on the three cases we considered and their relation to finite-time blow-up theory.

\section{Preliminaries}\label{sec:pre}
In this section, we will give some notations and basic lemmas. In the following, $C$ denotes a positive constant that may depend on $\Omega, \mu, \lambda$, and the initial data, which change from line to line.

We denote a ball in $\R^n$ with radius $R$ by
\[B_R\triangleq\left.\left\{x\in\R^n\right||x|<R\right\}. \]
For two $n \times n$  matrices $A=\{a_{ij}\}$ and $B=\{b_{ij}\}$,  the inner product of $A$ and $B$ is presented by $A\colon B$, that is,
\[A\colon  B\triangleq tr(A^TB)=\sum\limits_{i,j=1}^{n}a_{ij}b_{ij}.\]
When $X$ is a Banach space, for $q\in[1,\infty]$, 
\[L^{q}(0,T;X)=\{u~\text{:}~u(\cdot,t)\in X ~\text{for any} ~t\in (0,T), \text{and}~ \|u(\cdot,t)\|_X\in L^{q}(0,T) \}\]  
Similarly, for integer $k\ge 1$ and $p\in[1,\infty]$, $C([0,T];X)$ and $W^{k,p}(0,T;X)$ are defined under the corresponding norm.

\subsection{The Lam\'e bilinear form and a Fourier estimate}

For an open set $U\subset\R^n$, we define the bilinear form 
\begin{equation}\label{eq:form}
  B_U(v,z)=\int_U \bigl(\mu\nabla v:\nabla z+(\lambda+\mu)\div v\div z\bigr)dx,
\end{equation}
with
\[B_U(v,v)\geq\mu\|\nabla v\|_{L^2(U)}^2.\]
The divergence term is nonnegative since \eqref{eq:parameters}
gives $\lambda+\mu\geq0$. We omit the subscript
on the form when $U=\R^n$. The Fourier symbol of $L$ acts
diagonally along $\xi$ and on its orthogonal complement. We denote the following notations:
\begin{equation}\label{eq:symbol}
 \begin{gathered}
 M_n(\xi)=\mu|\xi|^2I+(\lambda+\mu)\xi\otimes\xi,\\
 M_n(\xi)\xi=(\lambda+2\mu)|\xi|^2\xi,\qquad
 M_n(\xi)\eta=\mu|\xi|^2\eta\quad(\eta\in\xi^\perp).
 \end{gathered}
\end{equation}
The following lemma establishes the $H^k$ estimate of the Lam\'e operator with specific external force conditions.
\begin{lemma}
\label{lem:fourier}
Assume that $f\in C_c^\infty(\R^n;\R^n)$ satisfying the following conditions
\begin{equation}\label{moment}
     \int f dx=0\quad(n=2,3),\qquad
 \int x_j f_i(x) dx=0\quad(n=2;\ i,j=1,2).
\end{equation}
Then the equation $L u=f$ has a unique solution $u\in L^2(\R^n)$, which belongs to $H^k(\R^n)$ for any integer $k\ge 0$, and its Fourier transform is given by
\begin{equation}\label{eq:inverse}
 \widehat u(\xi)=M_n(\xi)^{-1}\widehat f(\xi),\qquad \xi\ne0.
\end{equation}
Moreover, letting $s_3=1$ and $s_2=2$, it holds that for any integer $k\ge 0$, 
\begin{equation}\label{eq:fourier-est}
 \|u\|_{H^k}\leq C_k
 \left(\|f\|_{H^{\max\{k-2,0\}}}
       +\int_{\R^n}(1+|x|^{s_n})|f(x)| dx\right).
\end{equation}
\end{lemma}
\begin{proof}
Considering the Fourier transform
\[
 \widehat f(\xi)=\int_{\R^n}e^{-ix\cdot\xi}f(x)dx,
\]
by the moment condition \eqref{moment},  we have for each $i=1,\dots,n$,
\[
 \widehat f_i(\xi)=
 \begin{cases}
  \displaystyle\int_{\R^3}(e^{-ix\cdot\xi}-1)f_i(x)dx,& n=3,\\[8pt]
  \displaystyle\int_{\R^2}(e^{-ix\cdot\xi}-1+ix\cdot\xi)f_i(x)dx,& n=2.
 \end{cases}
\]
Combined the  following elementary bounds
\[
 |e^{-ix\cdot\xi}-1|\le |x||\xi|,\qquad
 |e^{-ix\cdot\xi}-1+ix\cdot\xi|\le \frac12|x|^2|\xi|^2,
\]
  with 
\[|M_n(\xi)^{-1}|\le \mu^{-1}|\xi|^{-2}\quad (\xi\ne 0)\] 
owing to  \eqref{eq:symbol},
it thus follows from \eqref{eq:inverse} that for $0<|\xi|\le 1$,
\[
 |\widehat f(\xi)|\le C|\xi|^{s_n}F_n,\qquad
 |\widehat u(\xi)|\le C|\xi|^{s_n-2}F_n,\qquad
 F_n=\int_{\R^n}|x|^{s_n}|f(x)|dx.
\]
Noting that 
\[
n-1+2(s_n-2)=
\begin{cases}
  0,& n=3,\\
  1,& n=2,
\end{cases}
\]
one obtains  after integration  over $\{|\xi|\le 1\}$ in polar coordinates that
\[
 \int_{|\xi|\le 1}|\widehat u(\xi)|^2 d\xi
 \le C F_n^2\int_0^1 r^{n+2s_n-5}dr
 \le C F_n^2.
\]
On the other hand, it holds that 
\[|\xi|^{-2}\le 2(1+|\xi|^2)^{-1},\ \forall |\xi|>1,\]
and thus that  for any integer $k\ge 0$,
\[
 \int_{|\xi|>1}(1+|\xi|^2)^k|\widehat u(\xi)|^2 d\xi
 \le C_k\int_{|\xi|>1}(1+|\xi|^2)^{\max\{k-2,0\}}|\widehat f(\xi)|^2 d\xi.
\]
Combining the low- and high-frequency bounds and applying Plancherel's theorem, we arrive at \eqref{eq:fourier-est}.
In particular, $u$ given by \eqref{eq:inverse} belongs to $H^k(\R^n)$ for all $k\ge 0$ and solves $L u=f$
in $\mathcal S'(\R^n)$. If $\tilde u\in L^2(\R^n)$ is another solution, we have
\[
 M_n(\xi)(\widehat u-\widehat{\tilde u})(\xi)=0,
\]
which yields $\supp(\widehat u-\widehat{\tilde u})\subset\{0\}$ and thus $u=\tilde u$ in $L^2(\R^n)$.
\end{proof}

\begin{rmk} We mention here that 
$\hat u$ satisfies an inverse linear bound, which leads to the square integrability near the origin in the 3D case. However, in the 2D case, the same bound would lead to a logarithmically divergent integral, that is the reason why we need to impose cancelation of the first-order moment in this case.
\end{rmk}

\subsection{Profiles, traces, and energy}\label{sec:profiles}

Recall  $d\in C^\infty(\overline\Omega)$ defined in Section \ref{1.5}, we can construct an
admissible profile by setting
\[
 \sigma(x)=
 \begin{cases}
  e^{-1/d(x)},&x\in\Omega,\\
  0,&x\notin\Omega.
 \end{cases}
\]

For $\alpha>0$, each derivative of $\sigma^\alpha$ in a boundary collar
is a sum of products of $e^{-\alpha/d}$, powers of $d^{-1}$, and
bounded smooth functions of the derivatives of $d$. For every
nonnegative integer $N$, one has
\[
 \lim_{s\rightarrow0}s^{-N}e^{-\alpha/s}=0 .
\]

Every interior derivative thus vanishes on the boundary and agrees
with its exterior counterpart. The choices $\alpha=1,1/2,\gamma$
give \eqref{eq:profile}. Multiplying by a smooth strictly positive
nonsymmetric factor gives further admissible profiles.

Sections~\ref{sec:three} and \ref{sec:two} aim to derive the boundedness of the source norms
and moments in \eqref{eq:fourier-est} by a constant times
$\varepsilon+\varepsilon^\gamma$. The trace theorem and Sobolev's inequality lead to
\[
 \begin{aligned}
 \|v\cdot\nabla v\|_{H^{1/2}(\partial\Omega)}
 &\leq C\|v\cdot\nabla v\|_{H^1(\Omega)}\\
 &\leq C\big(\|v\|_\infty\|\nabla v\|_{H^1}
                +\|\nabla v\|_\infty\|\nabla v\|_2\big)\\
 &\leq C\|v\|_{H^4(\R^n)}^2 .
 \end{aligned}
\]
Applying these bounds to the initial velocities gives
\begin{equation}\label{eq:trace-small}
 \begin{aligned}
 \|u_{0,\varepsilon}\|_{H^4}&\leq C(\varepsilon+\varepsilon^\gamma),\quad\|u_{0,\varepsilon}\cdot\nabla u_{0,\varepsilon}\|_{H^{1/2}(\partial\Omega)}
 \leq C(\varepsilon+\varepsilon^\gamma)^2 .
 \end{aligned}
\end{equation}

Since $\rho_{0,\varepsilon}=\varepsilon \sigma$ satisfies $\|\rho_{0,\varepsilon}\|_{L^\infty}\le C\varepsilon$, the initial physical energy can be estimated by
\begin{equation}\label{eq:energy}
 \begin{split}
 E_{0,\varepsilon}
 &=\int_{\R^n}
   \left(\frac12\rho_{0,\varepsilon}|u_{0,\varepsilon}|^2
       +\frac{A}{\gamma-1}\rho_{0,\varepsilon}^\gamma\right)dx \leq C\left[ \varepsilon(\varepsilon+\varepsilon^\gamma)^2+ \varepsilon^\gamma\right]\longrightarrow0, ~~~~~\text{as}~~\varepsilon\rightarrow 0.
 \end{split}
\end{equation} 
Notice that the kinetic energy only bounds $\|\sqrt\rho u\|_{L^2}$, while the unweighted norm $\|u\|_{L^2}$ also involves the velocity in the \emph{vacuum region}.

\section{Non-existence results for 3D isentropic case}\label{sec:three}

\subsection{Local classical solutions and the exterior resultant}

First, we recall the homogeneous spaces in $\R^3$:
\[
 \begin{gathered}
 D^{k,p}=\{f\in L^1_{loc}(\R^3):\|\nabla^kf\|_{L^p}<\infty\},\qquad D^k=D^{k,2},\\
 D_0^{1}=\{f\in L^{6}(\R^3):\|\nabla f\|_{L^2}<\infty\}.
 \end{gathered}
\]
Consider initial data $(\rho_0,u_0)$ satisfying
\begin{equation}\label{eq:CKdata}
 \begin{gathered}
 \rho_0,P_0\in H^3(\R^3),\qquad \rho_0\ge0,\qquad u_0\in D^1_0\cap D^3,\\
 L u_0+\nabla P_0=-\rho_0 g,\qquad g\in D^1_0,\qquad \sqrt{\rho_0}g\in L^2(\R^3).
 \end{gathered}
\end{equation}
By Cho-Kim \cite[Theorem 1.4]{CK}, when the external force and far-field density are zero, there exists
a unique local classical solution $(\rho,u)$ on $[0,T]$ for some $T>0$ satisfying \eqref{eq:CKclass},
where $-g$ plays the role of the compatibility function in \cite{CK} and all $\gamma>1$ are allowed
since $P_0\in H^3(\R^3)$. Using the interpolation inequality
\[
 \|\nabla^2 v\|_{L^2}^2\le C\|\nabla v\|_{L^2}\|\nabla^3v\|_{L^2},
\]
we have $$\nabla u\in C([0,T];H^2(\R^3)).$$ This together with $D^1_0(\R^3)\cap D^2(\R^3)\hookrightarrow L^\infty(\R^3)$  gives
\[
 u\in C([0,T];L^\infty(\R^3)),\qquad \nabla u\in L^\infty((0,T)\times\R^3).
\]
Combined this with $u_t\in L^\infty(0,T;D^1_0)$ gives $$u\in W^{1,\infty}(0,T;D^1_0(\R^3)).$$

For any $R>0$, take a cutoff function $\chi_R\in C_c^\infty(\R^3)$ equal to $1$ near $\overline{B_R}$, and define
\begin{equation}\label{eq:Q}
 \mathcal Q_R(v)_j=B(v,\chi_R e_j),\qquad j=1,2,3,
\end{equation}
it follows from \eqref{eq:form} and Cauchy-Schwarz inequality that
\[
 |\mathcal Q_R(v)|\le C_R\|\nabla v\|_{L^2},
\]
and thus $\mathcal Q_R$ is a bounded linear functional on $D^1_0(\R^3)$. If $L v=0$ holds outside a compact subset of $B_R$,
 one has that for any two cutoff functions $\chi_R$ and $\widetilde\chi_R$ equal to $1$ near $\overline{B_R}$, 
\[
 B(v,(\chi_R-\widetilde\chi_R)e_j)=\langle L v,(\chi_R-\widetilde\chi_R)e_j\rangle=0.
\]
Hence $\mathcal Q_R(v)$ does not depend on the choice of $\chi_R$ or $R$, and we denote this common value
by $\mathcal Q(v)$. We have the following lemma.

\begin{lemma}\label{lem:flux3}
Let $v\in D^1_0(\R^3)\cap L^2(\R^3)$. If $L v=0$ holds outside a bounded set, then $\mathcal Q(v)=0$.
\end{lemma}
\begin{proof}
Choosing $\chi\in C_c^\infty(\R^3)$ such that $\chi=1$ on $B_1$, and letting $\chi_S(x)=\chi(x/S)$, 
for $S$ sufficiently large, we have after integrating by parts that
\[
 \mathcal Q(v)_j=B(v,\chi_S e_j)=\int_{\R^3}v\cdot L(\chi_S e_j)dx.
\]
Note that every term in $L(\chi_S e_j)$ contains second-order derivatives of $\chi_S$, one has
\[
 \|L(\chi_S e_j)\|_{L^2}\le C S^{3/2-2}=C S^{-1/2}.
\]
By Cauchy-Schwarz inequality, we get
\[
 |\mathcal Q(v)_j|\le CS^{-1/2}\|v\|_{L^2}.
\]
This gives $\mathcal Q(v)=0$ by  letting $S\rightarrow\infty$.
\end{proof}

\subsection{Exterior extensions}

Set $E=\R^3\setminus\overline\Omega$ and let $\mathcal V(E)$ be the homogeneous exterior space
\[
 \mathcal V(E)=\overline{C_c^\infty(E;\R^3)}^{\|\nabla\cdot\|_{L^2(E)}}.
\]
Extending functions in $\mathcal V(E)$ by zero into $\Omega$ identifies $\mathcal V(E)$ with a closed
subspace of $D^1_0(\R^3)$ having zero trace on $\partial\Omega$. If 
\[v\in L^6(E),~~\,\nabla v\in L^2(E),~~\,\text{Tr }v=0\ \text{on}\ \partial\Omega,\] 
taking $\eta\in C_c^\infty(B_2)$ with $\eta=1$
on $B_1$ and choosing $\eta_S(x)=\eta(x/S)$, we get
\[
 \begin{aligned}
 \|\nabla(\eta_S v)-\nabla v\|_{L^2(E)}
 &\le \|\nabla v\|_{L^2(E\setminus B_S)}+CS^{-1}\|v\|_{L^2(B_{2S}\setminus B_S)}\\
 &\le \|\nabla v\|_{L^2(E\setminus B_S)}+C\|v\|_{L^6(B_{2S}\setminus B_S)}\rightarrow 0,
~~~~\text{as}~~~~S\rightarrow\infty.
\end{aligned}
\]
 Approximating $\eta_S v\in H^1_0(E\cap B_{2S})$ by $C_c^\infty(E;\R^3)$ functions gives $v\in\mathcal V(E)$.

Given $h\in H^{1/2}(\partial\Omega;\R^3)$, let $Z_h\in H^1(\R^3;\R^3)$ be an extension of $h$ supported in a fixed ball such that
\[
\text{Tr}Z_h=h\ \text{on}\ \partial\Omega,\qquad \|Z_h\|_{H^1(\R^3)}\le C_\Omega\|h\|_{H^{1/2}(\partial\Omega)}.
\]
Since $\lambda+\mu\ge0$, it deduces from \eqref{eq:form} that
\[
 |B_E(v,z)|\le C\|\nabla v\|_{L^2(E)}\|\nabla z\|_{L^2(E)},\qquad
 B_E(v,v)\ge\mu\|\nabla v\|_{L^2(E)}^2,~~~~\text{on}~~~\mathcal V(E).
\]
Therefore, Lax-Milgram's theorem yields a unique $z_h\in\mathcal V(E)$ satisfying
\[
 B_E(z_h,\varphi)=-B_E(Z_h,\varphi),\qquad \varphi\in\mathcal V(E).
\]
Defining 
\[H_3[h]=Z_h+z_h~ \text{on}~ E,\]
we have
\[
 L H_3[h]=0\ \text{in }E,\qquad \text{Tr }H_3[h]=h\ \text{on }\partial\Omega,\qquad
 H_3[h]\in L^6(E),\quad \nabla H_3[h]\in L^2(E).
\]
Then,  taking $\varphi=z_h$, it gives
\[
 \|\nabla H_3[h]\|_{L^2(E)}\le C\|\nabla Z_h\|_{L^2(\R^3)}\le C_\Omega\|h\|_{H^{1/2}(\partial\Omega)}.
\]
It is easy to check that $H_3[h]$ is unique and linear in $h$.
Extending $H_3[h]$ to $\Omega$ by $Z_h|_\Omega$, we obtain from \eqref{eq:Q} that
\begin{equation}\label{eq:Qtrace}
 |\mathcal Q(H_3[h])|\le C\|h\|_{H^{1/2}(\partial\Omega)}.
\end{equation}
The value of $\mathcal Q(H_3[h])$ is independent of the extension into $\Omega$,
since $\nabla\chi_R=0$ on $\Omega$ whenever $\overline\Omega\subset B_R$.

For constant boundary values on $\partial\Omega$, we have the following lemma.

\begin{lemma}\label{lem:capacity3}
For $b\in\R^3$, extending  $H_3[b]$ to $\R^3$ by setting 
\[H_3[b]=b\ \text{on}\ \Omega,\]
there exists a constant $C_1>0$ such that for all $b\in\R^3$,
\begin{equation}\label{dll-1}
 b\cdot\mathcal Q(H_3[b])\ge C_1|b|^2,\qquad |\mathcal Q(H_3[b])|\ge C_1|b|.
\end{equation}
\end{lemma}
\begin{proof}
For $b,c\in\R^3$ and $B_R\supset\overline\Omega$, note that $H_3[c]-\chi_R c$ has zero trace on $\partial\Omega$
and belongs to $\mathcal V(E)$, one has 
\[
B_E(H_3[b],H_3[c])=B_E(H_3[b],\chi_R c)=c\cdot\mathcal Q(H_3[b]).
\]
Recalling that both  $H_3[b]$ and $H_3[c]$ are constant inside $\Omega$, their gradients vanish on $\Omega$ and thus
\[ B_E(H_3[b],H_3[c])=B(H_3[b],H_3[c]).
\]
Furthermore, since the extended field $H_3[b]$ lies in $D^1_0(\R^3)$
and equals $b$ on $\Omega$, combining \eqref{eq:form} with Sobolev's inequality in $\R^3$ leads to
\[
 \begin{aligned}
 b\cdot\mathcal Q(H_3[b])=B(H_3[b],H_3[b])
 &\ge\mu\|\nabla H_3[b]\|_{L^2(\R^3)}^2\\
 &\ge C^{-1}\mu\|H_3[b]\|_{L^6(\R^3)}^2\\
 &\ge C^{-1}\mu|\Omega|^{1/3}|b|^2.
 \end{aligned}
\]
Thus,  the first inequality in \eqref{dll-1} is derived by choosing  $C_1=C^{-1}\mu|\Omega|^{1/3}>0$. And, the second one in \eqref{dll-1} follows
from Cauchy-Schwarz inequality 
\[b\cdot\mathcal Q(H_3[b])\le |b||\mathcal Q(H_3[b])|.\]
This completes the proof of Lemma \ref{lem:capacity3}
\end{proof}

\subsection{Instantaneous loss of square integrability}

With the above exterior properties at hand, we are now in a position to establish a criterion showing that a nonzero initial
exterior resultant rules out $u(x,t)\in L^2(\R^3)$ for small $t>0$.

\begin{theorem}\label{thm:criterion3}
Suppose that $(\rho_0,u_0)$ satisfies \eqref{eq:CKdata} and furthermore
\[u_0\in L^2(\R^3),\qquad\rho_0>0\ \text{in}\ \Omega,\qquad
\rho_0=0\ \text{in}\ \Omega^c.\]
Denote
\begin{equation}\label{eq:q0}
 h=\text{Tr}_{\partial\Omega}(g-u_0\cdot\nabla u_0),\qquad q_0=\mathcal Q(H_3[h]).
\end{equation}
If $q_0\ne0$, then there exists a $t_0\in(0,T]$, such that the unique solution $(\rho,u)$
in \eqref{eq:CKclass} satisfies
\begin{equation}\label{eq:loss3}
 u(x,t)\notin L^2(\R^3),\qquad 0<t<t_0.
\end{equation}
For the same initial data, the system \eqref{eq:CNS}--\eqref{initial_isentropic}
admits no solution in the class \eqref{eq:inhom} on any interval $[0,T_1]$ with $T_1>0$.
\end{theorem}

\begin{proof}
First, since 
\[g\in D^1_0(\R^3)\subset H^1_{loc}(\R^3),\quad u_0\in L^\infty(\R^3),\quad\nabla u_0\in H^2(\R^3),\]
Sobolev's embedding $H^1(\R^3)\hookrightarrow L^4(\R^3)$ gives
\[
 \|u_0\cdot\nabla u_0\|_{H^1(\Omega)}\le C\big(\|u_0\|_{L^\infty}(\|\nabla u_0\|_{L^2}+\|\nabla^2u_0\|_{L^2})+\|\nabla u_0\|_{L^4}^2\big)<\infty,
\]
which implies
\[g-u_0\cdot\nabla u_0\in H^1(\Omega)\quad \text{and}\quad h\in H^{1/2}(\partial\Omega).\]
Let $X(t,y)$ be the flow map defined by
\[
 \partial_t X(t,y)=u(t,X(t,y)),\qquad X(0,y)=y,
\]
it thus deduces from the continuity equation that
\[
\rho(t,X(t,y))=\rho_0(y)\exp\left(-\int_0^t\div u(s,X(s,y))ds\right).
\]
Since $u$ is bounded and Lipschitz function with respect to $x$ on $[0,T]$, $y\mapsto X(t,y)$ is a homeomorphism of $\R^3$
satisfying 
\[|X(t,y)-y|\le \|u\|_{L^\infty}t.\] 
Shrinking $T>0$ if necessary, 
we can fix $R>0$ such that
\[X(t,\overline\Omega)\subset\ B_R\ \text{on}\ [0,T].\]
Moreover, for any compact set $K\subset\Omega$, $\rho(t,x)$
has a positive lower bound on $[0,\tau_K]\times K$ for some $\tau_K>0$, while for any compact set $K\subset E$,
there exists $\tau_K>0$ such that
\[
 \rho(t,x)=P(t,x)=0\qquad (x\in K,\ 0\le t<\tau_K).
\]

For any $\psi\in C_c^\infty(E;\R^3)$, $\supp\psi$ lies outside $X(t,\overline\Omega)$ when $t\in(0,\tau_\psi)$
is sufficiently small, it holds
\[
 B(u(t),\psi)=0\qquad (0<t<\tau_\psi).
\]
Since $u\in W^{1,\infty}(0,T;D^1_0(\R^3))$, we may choose a set
$\mathcal G\subset(0,T)$ of full measure on which $u$ is strongly differentiable in $D^1_0(\R^3)$
with derivative $u_t$, the momentum equation holds in spatial distributions, and
\[\|u_t(t)\|_{D^1_0}\le\|u_t\|_{L^\infty(0,T;D^1_0)}.\]
This set is independent of $\psi$. Differentiating the preceding identity at each
$t\in\mathcal G\cap(0,\tau_\psi)$ gives
\[
 B(u_t(t),\psi)=0.
\]
For any sequence $t_k\in\mathcal G$ with $t_k\to0^+$, weak compactness gives
a subsequence (still denoted by $t_k$) such that
\[
u_t(t_k)\rightharpoonup w\quad\text{weakly in }D^1_0(\R^3).
\]
For each compact set $K\subset\Omega$ and all sufficiently large $k$, the momentum equation on $K$ reads
\begin{equation}\label{123}
     u_t(t_k)=-\rho(t_k)^{-1}\big(L u(t_k)+\nabla P(t_k)\big)-u(t_k)\cdot\nabla u(t_k).
\end{equation}
It follows from \eqref{eq:CKclass} that 
\[\nabla u\in C([0,T];H^2(\R^3)),\qquad \rho\ge c_K>0\ \text{on}\ [0,\tau_K]\times K,\]
the right-hand side of \eqref{123} converges in $L^2(K)$ to
\[
-\rho_0^{-1}(L u_0+\nabla P_0)-u_0\cdot\nabla u_0=g-u_0\cdot\nabla u_0,
\] 
therefore we have
\[
 w=g-u_0\cdot\nabla u_0\quad\text{in }\Omega.
\]
In the meanwhile, letting $t_k\rightarrow 0^+$ in $B(u_t(t_k),\psi)=0$, we deduce that 
\[L w=0~ \text{in} ~E.\]
Since $w\in H^1_{loc}(\R^3)$,
its interior and exterior traces agree on $\partial\Omega$ and equal $h$ in \eqref{eq:q0}. By uniqueness
of the exterior problem, $w$ coincides with
\begin{equation}\label{eq:w3}
 w_0=g-u_0\cdot\nabla u_0\ \text{in }\Omega,\qquad w_0=H_3[h]\ \text{in }E.
\end{equation}
Since $w_0$ does not depend on the chosen subsequence,  one has 
\[u_t(t)\rightharpoonup w_0~ \text{weakly}~ \text{in}~ D^1_0(\R^3),~~~\text{as}~~t\to0^+~~\text{through}~~\mathcal G,\]
and hence
\[
 \mathcal Q_R(u_t(t))\longrightarrow\mathcal Q_R(w_0)=q_0.
\]

Note that at $t=0$, \eqref{eq:CKdata} implies 
\[L u_0=0~ \text{in} ~E,\] 
together with $u_0\in D^1_0(\R^3)\cap L^2(\R^3)$
and Lemma~\ref{lem:flux3}, this gives 
\[\mathcal Q_R(u_0)=\mathcal Q(u_0)=0.\]
Writing
\[
 u(t)-u_0=\int_0^t u_t(s)ds\quad\text{in }D^1_0(\R^3)
\]
and applying $\mathcal Q_R$, we arrive at
\begin{equation}\label{eq:Qexpansion}
 \mathcal Q(u(t))=\mathcal Q_R(u(t))=\int_0^t\mathcal Q_R(u_t(s))ds=tq_0+o(t)\quad\text{as }t\rightarrow 0^+,
\end{equation}
where we used the fact that $X(t,\overline\Omega)\subset B_R$ ensures $L u(t)=0$ outside $B_R$.
When $q_0\ne0$, \eqref{eq:Qexpansion} shows that there exists $t_0\in(0,T]$ such that
\[
 |\mathcal Q(u(t))|\ge \frac{1}{2}t|q_0|>0\qquad (0<t<t_0).
\]
Applying Lemma~\ref{lem:flux3} at each $t\in(0,t_0)$ immediately yields \eqref{eq:loss3}.

Suppose that $(\bar\rho,\bar u)$ is a solution in the class \eqref{eq:inhom} on $[0,T_1]$
with the same initial data. Set 
\[a_0=\bar u_t(0)\in H^1(\R^3),\qquad \bar P=A\bar\rho^\gamma.\]
Since $\gamma>1$ and 
\[\bar\rho(t)\to\rho_0\ \text{in}\ H^1\cap L^\infty,\]
we have
\[\nabla\bar P(t)\to\nabla P_0\ \text{in}\ L^2.\]
Then we pass to the limit in the momentum equation, which together with \eqref{eq:CKdata} gives
\[
 \rho_0(a_0+u_0\cdot\nabla u_0-g)=0,\qquad
 a_0=g-u_0\cdot\nabla u_0\quad\text{in }\Omega.
\]
For each $\psi\in C_c^\infty(E;\R^3)$, the flow of $\bar u$ keeps $\supp\psi$ in vacuum
for all sufficiently small $t>0$. Thus 
\[B(\bar u(t),\psi)=B(u_0,\psi)=0.\]
Since 
\[(\bar u(t)-u_0)/t\to a_0\ \text{in}\ H^1(\R^3),\]
we obtain $B(a_0,\psi)=0$ and hence
$La_0=0$ in $E$. The interior and exterior traces of $a_0$ agree on $\partial\Omega$ and equal $h$.
As $a_0\in D^1_0(\R^3)$, exterior uniqueness gives $a_0|_E=H_3[h]$.
Then it follows that $\mathcal Q(a_0)=q_0\ne0$, whereas Lemma~\ref{lem:flux3} gives
$\mathcal Q(a_0)=0$ since $a_0\in L^2(\R^3)$. This contradiction proves Theorem~\ref{thm:criterion3}.
\end{proof}

\subsection{Construction of 3D initial data}

\begin{prop}\label{prop:data3}
Given a $\sigma\in C_c^\infty(\R^3)$ satisfying \eqref{eq:profile} and a nonzero $b\in\R^3$. For every $\varepsilon>0$
sufficiently small, there exist solutions $(u_{0,\varepsilon},\rho_{0,\varepsilon})$ and $g_\varepsilon$ satisfying \eqref{eq:main-data}
and \eqref{eq:CKdata} such that
\[
 \mathcal Q\big(H_3[\text{Tr}_{\partial\Omega}(g_\varepsilon-u_{0,\varepsilon}\cdot\nabla u_{0,\varepsilon})]\big)\ne0.
\]
\end{prop}
\begin{proof}
Choose $\varphi\in C_c^\infty(\Omega)$ with $\varphi\ge0$, $\varphi\not\equiv0$, and set
\[
 \begin{gathered}
 c=\frac{\int_\Omega \sigma dx}{\int_\Omega \sigma\varphi dx}>0,\qquad a(x)=1-c\varphi(x),\\
 \rho_{0,\varepsilon}=\varepsilon \sigma,\qquad P_{0,\varepsilon}=A\varepsilon^\gamma \sigma^\gamma.
 \end{gathered}
\]
Then $a(x)=1$ near $\partial\Omega$ and $\int_\Omega \sigma(x)a(x)dx=0$. Consider
\begin{equation}\label{eq:construct3}
 L u_{0,\varepsilon}=-\varepsilon \sigma a b-\nabla P_{0,\varepsilon}=f_\varepsilon.
\end{equation}
From Section~\ref{sec:profiles}, $f_\varepsilon\in C_c^\infty(\R^3;\R^3)$ and
\[
 \int_{\R^3}f_\varepsilon(x)dx=-\varepsilon b\int_\Omega \sigma(x)a(x)dx-\int_{\R^3}\nabla P_{0,\varepsilon}(x)dx=0.
\]
Moreover, all $H^k$-norms and first-order moments of $\varepsilon \sigma a b$ and $\nabla P_{0,\varepsilon}$ are bounded
by $C_k\varepsilon$ and $C_k\varepsilon^\gamma$. By Lemma~\ref{lem:fourier} ($n=3$), \eqref{eq:construct3} has a unique
$L^2$ solution $u_{0,\varepsilon}$ satisfying
\[
 u_{0,\varepsilon}\in\bigcap_{k\ge0}H^k(\R^3),\qquad
 \|u_{0,\varepsilon}\|_{H^k(\R^3)}\le C_k(\varepsilon+\varepsilon^\gamma)\quad (k\ge0),
\]
so $u_{0,\varepsilon}\in D^1_0(\R^3)\cap D^3(\R^3)$ and $L u_{0,\varepsilon}=0$ in $E$.

Let $\zeta\in C_c^\infty(\R^3)$ satisfy $\zeta=1$ in a neighborhood of $\overline\Omega$, and set
\[
 g_\varepsilon=(\zeta-c\varphi)b\in C_c^\infty(\R^3;\R^3).
\]
Clearly $g_\varepsilon=ab$ in $\Omega$ and $g_\varepsilon=b$ near $\partial\Omega$. Since $\rho_{0,\varepsilon}=0$
outside $\Omega$, \eqref{eq:construct3} gives
\[
 L u_{0,\varepsilon}+\nabla P_{0,\varepsilon}=-\rho_{0,\varepsilon}g_\varepsilon\quad\text{in }\R^3,
\]
and $\sqrt{\rho_{0,\varepsilon}}g_\varepsilon\in C_c^\infty(\R^3)\subset L^2(\R^3)$, so \eqref{eq:main-data}
and \eqref{eq:CKdata} are satisfied. Let
\[
 q_\varepsilon=\text{Tr}_{\partial\Omega}(u_{0,\varepsilon}\cdot\nabla u_{0,\varepsilon}),\qquad
 h_\varepsilon=b-q_\varepsilon.
\]
From \eqref{eq:trace-small} and \eqref{eq:Qtrace}, we have
\[
 \mathcal Q(H_3[h_\varepsilon])=\mathcal Q(H_3[b])-\mathcal Q(H_3[q_\varepsilon]),\]
and
 \[|\mathcal Q(H_3[q_\varepsilon])|\le C\|q_\varepsilon\|_{H^{1/2}(\partial\Omega)}\le C(\varepsilon+\varepsilon^\gamma)^2.
\]
Recall from Lemma~\ref{lem:capacity3} that 
\[|\mathcal Q(H_3[b])|\ge C_1|b|>0.\] 
For $\varepsilon>0$ small enough
such that 
\[C(\varepsilon+\varepsilon^\gamma)^2\le \frac{1}{2}C_1|b|,\] 
we obtain
\[
 |\mathcal Q(H_3[h_\varepsilon])|\ge \frac{1}{2}|\mathcal Q(H_3[b])|>0.
\]
\end{proof}

Proposition~\ref{prop:data3} provides a family satisfying \eqref{eq:main-data}.
For any such family, \eqref{eq:CKdata} holds, and \eqref{eq:trace-small} and \eqref{eq:Qtrace} give
\[|q_0-\mathcal Q(H_3[b])|\le C C_4^2(\varepsilon+\varepsilon^\gamma)^2,\]
where $C_4$ is the uniform
constant in \eqref{eq:main-data} for $k=4$. Thus $q_0\ne0$ for all sufficiently small
$\varepsilon$ by Lemma~\ref{lem:capacity3}. 

Theorem~\ref{thm:criterion3} together with \eqref{eq:energy} then yield Theorem~\ref{thm:main3}.

\section{Non-existence results for 2D isentropic case}\label{sec:two}

\subsection{Circular means and exterior extensions}

Without loss of generality, assume $\Omega$ contains the origin $0$. Note from \eqref{eq:parameters} that 
\[
 \lambda+\mu\ge 0,\qquad \lambda+2\mu>0.
\]
We first prove a basic property of circular means for exterior solutions of equation $L v=0$.

\begin{lemma}\label{lem:mean2}
Let $v\in H^1_{loc}(\{|x|>R_0\};\R^2)$ satisfy
\[
 L v=0\ \text{in }\{|x|>R_0\},\qquad \int_{|x|>R_0}|\nabla v(x)|^2 dx<\infty.
\]
Then the circular mean
\[
 M_v(\sigma)=\frac1{2\pi}\int_0^{2\pi}v(\sigma\cos\theta,\sigma\sin\theta)d\theta\qquad (\sigma>R_0)
\]
does not depend on $\sigma>R_0$, and $M_v(\sigma)=0$ whenever $v\in L^2(\{|x|>R_0\})$.
\end{lemma}

\begin{proof}
By standard elliptic theory, $v$ is smooth for $|x|>R_0$. Since $\lambda+2\mu>0$, taking $\div$ of $L v=0$ gives
\[
 (\lambda+2\mu)\Delta\div v=0,
\]
and applying $\Delta$ to $L v=0$ gives
\[
 \mu\Delta^2 v=-(\lambda+\mu)\nabla\Delta\div v=0\quad\text{in }\{|x|>R_0\}.
\]
Note that 
\begin{equation}\label{laplace}
    \Delta v=\partial_r^2v+\sigma^{-1}\partial_rv+\sigma^{-2}\partial_\theta^2v
\end{equation}
in polar coordinates $(\sigma,\theta)$,
integrating \eqref{laplace} over $\theta\in[0,2\pi]$, we find that
\[
 \frac{1}{2\pi}\int_0^{2\pi}\Delta v(\sigma\cos\theta,\sigma\sin\theta)d\theta
 =\left(\partial_r^2+\frac{1}{\sigma}\partial_r\right)M_v(\sigma).
\]
Applying this relation twice to $\Delta^2 v=0$ yields
\[
 \left(\frac{d^2}{dr^2}+\frac{1}{\sigma}\frac{d}{dr}\right)^2 M_v(\sigma)
 =M_v^{(4)}(\sigma)+\frac{2}{\sigma}M_v^{(3)}(\sigma)-\frac{1}{\sigma^2}M_v''(\sigma)+\frac{1}{\sigma^3}M_v'(\sigma)=0,\qquad \sigma>R_0.
\]
Letting $s=\log \sigma$ and $N(s)=M_v(e^s)$, we obtain
\[
 N^{(4)}(s)-4N^{(3)}(s)+4N''(s)=0.
\]
Solving this equation gives
\[
 M_v(\sigma)=a+b\log \sigma+cr^2+dr^2\log \sigma,
\]
where $a,b,c,d\in\R^2$ are constant vectors. By Jensen's inequality, we have
\[
 \int_{R_0}^\infty|M_v'(\sigma)|^2r dr\leq\frac1{2\pi}\int_{|x|>R_0}|\partial_rv(x)|^2 dx
 \leq\frac1{2\pi}\int_{|x|>R_0}|\nabla v(x)|^2 dx<\infty.
\]
Since
\[
 M_v'(\sigma)=\frac{b}{\sigma}+2cr+d(2r\log \sigma+\sigma),\qquad\int_{R_0}^\infty \sigma^{-1}dr=\infty,
\]
the integrability of $ |M_v'(\sigma)|^2 \sigma $ from $R_0$ to $\infty$ implies
$d=c=b=0$, so 
\[M_v(\sigma)=a,\quad \sigma>R_0.\]
Moreover, for any $S>R_0$, Jensen's inequality yields
\[
 \int_{R_0<|x|<S}|v(x)|^2 dx\geq2\pi\int_{R_0}^S|M_v(\sigma)|^2r dr=\pi|a|^2(S^2-R_0^2).
\]
If $v\in L^2(\{|x|>R_0\})$, letting $S\rightarrow\infty$ gives $a=0$.
\end{proof}

Based on Lemma~\ref{lem:mean2}, we have the following exterior extension lemma in $E=\R^2\setminus\overline\Omega$.

\begin{lemma}\label{lem:extension2}
For any $h\in H^{1/2}(\partial\Omega;\R^2)$, there exists a unique exterior solution $H_2[h]\in H^1_{loc}(\overline E;\R^2)$
satisfying
\[
 L H_2[h]=0\ \text{in }E,\qquad \nabla H_2[h]\in L^2(E),\qquad \text{Tr}_{\partial\Omega}H_2[h]=h.
\]
Let $K_\Omega(h)\in\R^2$ denote the constant circular mean of $H_2[h]$ on circles enclosing $\overline\Omega$.
Then $H_2$ and $K_\Omega$ are linear, and there exists a constant $C_2>0$ such that
\begin{equation}\label{eq:Kbound}
 |K_\Omega(h)|\leq C_2\|h\|_{H^{1/2}(\partial\Omega)},\qquad H_2[b]\equiv b,\qquad K_\Omega(b)=b
\end{equation}
for every constant vector $b\in\R^2$. In addition, if $H_2[h]\in L^2(E)$, then $K_\Omega(h)=0$.
\end{lemma}

\begin{proof}
Since $0\in\Omega$, we can take $a>0$ small enough so that $\overline{B_a}\subset\Omega$. If $z\in H^1_{loc}(\overline E;\R^2)$
satisfies $\text{Tr}_{\partial\Omega}z=0$ and $\nabla z\in L^2(E)$, we extend $z$ by zero on $\Omega$, so $z=0$ on $B_a$.
Then $z$ satisfies the logarithmic Hardy inequality
\begin{equation}\label{eq:Hardy}
 \int_{|x|>a}\frac{|z(x)|^2}{|x|^2\log^2(|x|/a)}dx\leq4\int_{\R^2}|\nabla z(x)|^2 dx.
\end{equation}
To check \eqref{eq:Hardy}, for $\omega\in\mathbb S^1$ put
\[
 y(s)=z(ae^s\omega)\qquad (s>0),
\]
which vanishes near $s=0$. Integrating by parts on $(0,S)$ and applying Cauchy-Schwarz inequality, we get
\[
 \begin{aligned}
 \int_0^S\frac{|y(s)|^2}{s^2}ds
 &=-\frac{|y(S)|^2}{S}+2\int_0^S\frac{y(s)\cdot y'(s)}{s}ds\\
 &\leq2\left(\int_0^S\frac{|y(s)|^2}{s^2}ds\right)^{1/2}\left(\int_0^S|y'(s)|^2 ds\right)^{1/2},
 \end{aligned}
\]
which gives
\[
 \int_0^S\frac{|y(s)|^2}{s^2}ds\le 4\int_0^S |y'(s)|^2 ds.
\]
Letting $S\rightarrow\infty$, setting $\sigma=ae^s$ and integrating over $\omega\in\mathbb S^1$, we obtain
\[
 \int_{\mathbb S^1}\int_a^\infty\frac{|z(\sigma\omega)|^2}{\sigma\log^2(\sigma/a)}dr d\omega
 \le 4\int_{\mathbb S^1}\int_a^\infty|\partial_rz(\sigma\omega)|^2r dr d\omega\le 4\int_{\R^2}|\nabla z(x)|^2 dx,
\]
and \eqref{eq:Hardy} follows.

Let $\mathcal V$ denote the closure of $C_c^\infty(E;\R^2)$ under $\|\nabla\cdot\|_{L^2(E)}$. On any bounded domain
$E\cap B_M$ ($M>a$), \eqref{eq:Hardy} gives
\[
 \|z\|_{L^2(E\cap B_M)}\leq C_M\|\nabla z\|_{L^2(E)}
\]
for $z\in\mathcal V$. Conversely, if $z\in H^1_{loc}(\overline E;\R^2)$ satisfies \[\text{Tr}_{\partial\Omega}z=0,\qquad \nabla z\in L^2(E),\]
take $\eta\in C^\infty(\R)$ with $\eta=1$ on $(-\infty,1]$ and $\eta=0$ on $[2,\infty)$,
and define
\[
 \tilde\chi_R(x)=\eta\left(\frac{\log(|x|/a)}{\log(R/a)}\right)\ \ (|x|>a),\qquad \tilde\chi_R(x)=1\ \ (|x|\le a)
\]
for $R>a$. Note that $\nabla\tilde\chi_R$ is compact supported and we have
\[
 |\nabla\tilde\chi_R(x)|\le \frac{C}{|x|\log(R/a)}\le \frac{2C}{|x|\log(|x|/a)},
\]
so \eqref{eq:Hardy} implies
\[
 \|\nabla(\tilde\chi_Rz)-\nabla z\|_{L^2(E)}^2\leq2\int_{|x|>R}|\nabla z(x)|^2 dx
 +C\int_{|x|>R}\frac{|z(x)|^2}{|x|^2\log^2(|x|/a)}dx\longrightarrow0
\]
as $R\rightarrow\infty$.

Given $h\in H^{1/2}(\partial\Omega;\R^2)$, let $V\in H^1(E;\R^2)$ be an extension of $h$, with
\[
\text{Tr }V=h\ \text{on}\ \partial\Omega,\qquad \|V\|_{H^1(E)}\le C\|h\|_{H^{1/2}(\partial\Omega)}.
\]
By \eqref{eq:form} and $\lambda+\mu\ge0$, applying Lax-Milgram's theorem on $\mathcal V$ gives a unique $z\in\mathcal V$ satisfying
\[
 B_E(z,\phi)=-B_E(V,\phi),\qquad \forall\phi\in\mathcal V.
\]
Set 
\[H_2[h]=V+z~ \text{in}~ E,\]
and taking $\phi=z$ gives
\[
 \mu\|\nabla z\|_{L^2(E)}^2\le B_E(z,z)\le C\|\nabla V\|_{L^2(E)}\|\nabla z\|_{L^2(E)},
\]
which combined with \eqref{eq:Hardy} yields
\[
 \|\nabla H_2[h]\|_{L^2(E)}+\|H_2[h]\|_{H^1(E\cap B_M)}\leq C_M\|h\|_{H^{1/2}(\partial\Omega)}\qquad (M>a).
\]
For uniqueness, if $\bar H_2\in H^1_{loc}(\overline E;\R^2)$ also satisfies 
\[L\bar H_2=0~ \text{in}~E,\qquad\nabla\bar H_2\in L^2(E),\qquad\text{Tr }\bar H_2=h,\]
then $H_2[h]-\bar H_2\in\mathcal V$ satisfies
\[
 B_E(H_2[h]-\bar H_2,H_2[h]-\bar H_2)=0,
\]
so 
\[\nabla(H_2[h]-\bar H_2)=0\ \text{in}\ E,\qquad  H_2[h]=\bar H_2.\]
It follows that $H_2[h]$ is linear in $h$, and for any
constant $b\in\R^2$ we have
\[H_2[b]\equiv b,\qquad K_\Omega(b)=b.\]
Moreover, fixing $R>0$ with $\overline\Omega\subset B_R$
and letting $A_R=B_{2R}\setminus\overline{B_R}$, Lemma~\ref{lem:mean2} gives
\[
 K_\Omega(h)=\frac{1}{|A_R|}\int_{A_R}H_2[h](x)dx,
\]
so
\[
 |K_\Omega(h)|\leq|A_R|^{-1/2}\|H_2[h]\|_{L^2(A_R)}\leq C_2\|h\|_{H^{1/2}(\partial\Omega)},
\]
and $K_\Omega(h)=0$ whenever $H_2[h]\in L^2(E)$.
\end{proof}

\subsection{Non-existence criterion in two dimensions}

Next, we state a criterion for non-existence of solutions in the class \eqref{eq:inhom}.

\begin{theorem}\label{thm:criterion2}
Let $\rho_0\in C_c^\infty(\R^2)$ satisfy \eqref{compact} and $u_0\in H^m(\R^2)$ ($m\geq4$). Assume that
\begin{equation}\label{eq:compat2}
 L u_0+\nabla P_0=-\rho_0g,\qquad P_0=A\rho_0^\gamma
\end{equation}
holds in $\R^2$, where $g\in C^\infty(\overline\Omega;\R^2)$ and $\rho_0 g=0$ outside $\Omega$. If
\begin{equation}\label{eq:criterion2}
 K_\Omega\big(\text{Tr}_{\partial\Omega}(g-u_0\cdot\nabla u_0)\big)\ne0,
\end{equation}
then for any $T>0$, the system \eqref{eq:CNS}--\eqref{initial_isentropic} has no solution $(\rho,u)$ in the class \eqref{eq:inhom}.
In particular, when $\text{Tr}_{\partial\Omega}g=b\in\R^2\setminus\{0\}$ is constant, \eqref{eq:criterion2} holds if
\begin{equation}\label{eq:small2}
 C_2\|\text{Tr}_{\partial\Omega}(u_0\cdot\nabla u_0)\|_{H^{1/2}(\partial\Omega)}<|b|.
\end{equation}
\end{theorem}

\begin{proof}
Suppose $(\rho,u)$ is a solution in \eqref{eq:inhom} on $[0,T]$ for some $T>0$, and let
\[
 w=u_t(0)\in H^1(\R^2).
\]
From \eqref{eq:inhom}, as $t\rightarrow 0$ we have
\[
 \begin{gathered}
 \rho(t)\longrightarrow\rho_0\ \text{in }L^\infty(\R^2),\\
 u_t(t)\longrightarrow w\ \text{in }L^2(\R^2),\\
 L u(t)\longrightarrow L u_0\ \text{in }L^2(\R^2),\\
 \rho(t)u(t)\cdot\nabla u(t)\longrightarrow\rho_0 u_0\cdot\nabla u_0\ \text{in }L^2(\R^2).
 \end{gathered}
\]
Since 
\[\nabla P=A\gamma\rho^{\gamma-1}\nabla\rho,\qquad 0\le\rho(t,x)\le M\] 
on $[0,T]\times\R^2$, we also have
\[\|\rho(t)^{\gamma-1}-\rho_0^{\gamma-1}\|_{L^\infty}\rightarrow 0\quad \text{as}\quad t\rightarrow 0,\]
which gives
\[
 \begin{aligned}
 \|\nabla P(t)-\nabla P_0\|_{L^2}
 \leq A\gamma\big(&\|\rho(t)^{\gamma-1}\|_{L^\infty}\|\nabla\rho(t)-\nabla\rho_0\|_{L^2}\\
 &+\|\rho(t)^{\gamma-1}-\rho_0^{\gamma-1}\|_{L^\infty}\|\nabla\rho_0\|_{L^2}\big)\longrightarrow0.
 \end{aligned}
\]
Passing to $t\rightarrow 0$ in the momentum equation and using \eqref{eq:compat2}, we obtain
\[
 \rho_0(w+u_0\cdot\nabla u_0-g)=0\quad\text{in }\R^2.
\]
Since $\rho_0>0$ in $\Omega$, we get
\[
 w=g-u_0\cdot\nabla u_0\quad\text{in }\Omega.
\]

On the other hand, for small time $t>0$, since $u\in C([0,T];W^{1,\infty}(\R^2))$, we get any compact subset $K\subset E$ stays outside $\supp_x\rho(t)$, and
\[\rho(t)=P(t)=0\ \text{and}\ L u(t)=0\ \text{on}\ K.\]  
Since $u\in C^1([0,T];H^1(\R^2))$, we have
\[t^{-1}(u(t)-u_0)\rightarrow w\ \text{in}\ H^1(\R^2)\quad \text{as}\quad t\rightarrow 0,\]
which gives
\[
 \left\|L\left(\frac{u(t)-u_0}{t}-w\right)\right\|_{H^{-1}(\R^2)}
 \leq C\left\|\frac{u(t)-u_0}{t}-w\right\|_{H^1(\R^2)}\longrightarrow0.
\]
Testing with any $\psi\in C_c^\infty(E;\R^2)$ shows that
\[
 L w=0\quad\text{in }E.
\]

Since $w\in H^1(\R^2)$, its traces from $\Omega$ and $E$ match on $\partial\Omega$ and equal
\[
 h=\text{Tr}_{\partial\Omega}(g-u_0\cdot\nabla u_0).
\]
By uniqueness in Lemma~\ref{lem:extension2}, we have
\[
 w|_E=H_2[h].
\]
Because $w|_E\in L^2(E)$, Lemma~\ref{lem:extension2} implies $K_\Omega(h)=0$, which contradicts \eqref{eq:criterion2}.
When $\text{Tr}_{\partial\Omega}g=b\ne0$, \eqref{eq:Kbound} gives
\[
 \big|K_\Omega\big(\text{Tr}_{\partial\Omega}(g-u_0\cdot\nabla u_0)\big)-b\big|
 \leq C_2\|\text{Tr}_{\partial\Omega}(u_0\cdot\nabla u_0)\|_{H^{1/2}(\partial\Omega)},
\]
so \eqref{eq:criterion2} follows from \eqref{eq:small2}.
\end{proof}

\subsection{Construction of 2D initial data}

\begin{prop}\label{prop:data2}
Let $\sigma\in C_c^\infty(\R^2)$ satisfy \eqref{eq:profile} and $b=(b_1,b_2)^T\in\R^2\setminus\{0\}$. For every $\varepsilon>0$
sufficiently small, there exist $(u_{0,\varepsilon},\rho_{0,\varepsilon},g_\varepsilon)$ satisfying \eqref{eq:main-data}
and the local existence assumptions of Li-Liang \cite[Theorem 1.2]{LL} such that
\[
 K_\Omega\big(\text{Tr}_{\partial\Omega}(g_\varepsilon-u_{0,\varepsilon}\cdot\nabla u_{0,\varepsilon})\big)\ne0.
\]
\end{prop}
\begin{proof}
Fix $\psi\in C_c^\infty(\Omega)$ with $\psi\ge0$ such that $\psi>0$ on an open ball $B'\subset\Omega$.
Denote $X(x)=(1,x_1,x_2)^T$ and define
\[
 G=\int_\Omega \sigma(x)\psi(x)X(x)X(x)^T dx,\qquad
 m_r=\int_\Omega \sigma(x)X(x)dx,\qquad
 P_r=A\int_\Omega \sigma(x)^\gamma dx.
\]
For any nonzero vector $c=(c_0,c_1,c_2)^T\in\R^3$, 
\[c^T X(x)=c_0+c_1 x_1+c_2 x_2\neq 0\ \text{a.e. on} \ B',\]
therefore
\[
 c^T G c=\int_\Omega \sigma(x)\psi(x)\big(c^T X(x)\big)^2 dx>0,
\]
and the matrix $G$ is invertible. Let
\[
 \begin{aligned}
 c_1&=G^{-1}\big((0,\varepsilon^{\gamma-1}P_r,0)^T-b_1 m_r\big),\\
 c_2&=G^{-1}\big((0,0,\varepsilon^{\gamma-1}P_r)^T-b_2 m_r\big).
 \end{aligned}
\]
Choose $\zeta\in C_c^\infty(\R^2)$ satisfying $\zeta=1$ near $\overline\Omega$, and set
\[
 g_{\varepsilon,i}(x)=\zeta(x)b_i+\psi(x)X(x)^T c_i,\qquad i=1,2.
\]
Then 
\[g_\varepsilon\in C_c^\infty(\R^2;\R^2),\qquad g_\varepsilon=b~\text{near}~\partial\Omega.\]
Since $\gamma>1$,
we have $\varepsilon^{\gamma-1}\le 1$ for $\varepsilon\in(0,1]$, thus
\[
 |c_i|\le C,\qquad \|g_\varepsilon\|_{C^k(\R^2)}\le C_k.
\]

Integrating $\sigma X g_{\varepsilon,i}$ over $\Omega$ gives
\[
 \begin{aligned}
 \int_\Omega \sigma(x)X(x)g_{\varepsilon,i}(x)dx
 &=b_i\int_\Omega \sigma(x)X(x)dx+\left(\int_\Omega \sigma(x)\psi(x)X(x)X(x)^T dx\right)c_i\\
 &=b_i m_r+Gc_i.
 \end{aligned}
\]
By the definition of $c_1$ and $c_2$, since 
\[\rho_{0,\varepsilon}=\varepsilon \sigma,\qquad\int_{\R^2}P_{0,\varepsilon}dx=\varepsilon^\gamma P_r, \]
multiplying the above equality by $\varepsilon$ gives
\begin{equation}\label{eq:momentsg2}
 \int_{\R^2}\rho_{0,\varepsilon}g_\varepsilon dx=0,\qquad
 \int_{\R^2}x_j\rho_{0,\varepsilon}g_{\varepsilon,i}dx=\delta_{ij}\int_{\R^2}P_{0,\varepsilon}dx,\qquad i,j=1,2.
\end{equation}
Set
\[
 f_\varepsilon=-\rho_{0,\varepsilon}g_\varepsilon-\nabla P_{0,\varepsilon}\in C_c^\infty(\R^2;\R^2).
\]
Integrating by parts gives
\[
 \int_{\R^2}\partial_i P_{0,\varepsilon}dx=0,\qquad
 \int_{\R^2}x_j\partial_i P_{0,\varepsilon}dx=-\delta_{ij}\int_{\R^2}P_{0,\varepsilon}dx,
\]
which combined with \eqref{eq:momentsg2} yields
\begin{equation}\label{eq:momentsf2}
 \int_{\R^2}f_\varepsilon(x)dx=0,\qquad
 \int_{\R^2}x_j f_{\varepsilon,i}(x)dx=0,\qquad i,j=1,2.
\end{equation}

Since $\supp f_\varepsilon\subset\overline\Omega$ and $\|g_\varepsilon\|_{C^k}\le C_k$ for $\varepsilon\in(0,1]$,
all $H^k$-norms and second-order moments of $f_\varepsilon$ are bounded by $C_k(\varepsilon+\varepsilon^\gamma)$.
By Lemma~\ref{lem:fourier} with $n=2$, there exists a unique $L^2$ solution $u_{0,\varepsilon}$ to
$L u_{0,\varepsilon}=f_\varepsilon$ satisfying
\[
 u_{0,\varepsilon}\in\bigcap_{k\geq0}H^k(\R^2),\qquad
 \|u_{0,\varepsilon}\|_{H^k(\R^2)}\leq C_k(\varepsilon+\varepsilon^\gamma)\quad (k\ge0).
\]
Hence \eqref{eq:main-data} holds. Moreover, we have
\[
 \begin{gathered}
 L u_{0,\varepsilon}+\nabla P_{0,\varepsilon}=\sqrt{\rho_{0,\varepsilon}}G_{0,\varepsilon},\\
 G_{0,\varepsilon}=-\sqrt{\rho_{0,\varepsilon}}g_\varepsilon\in C_c^\infty(\R^2;\R^2)\subset L^2(\R^2),
 \end{gathered}
\]
where $\sqrt \sigma\in C_c^\infty(\R^2)$ by Section~\ref{sec:profiles}. Thus the initial data satisfy the assumptions of
Li-Liang \cite[Theorem 1.2]{LL}. On the other hand, from $\text{Tr}_{\partial\Omega}g_\varepsilon=b$, \eqref{eq:trace-small}
and \eqref{eq:Kbound}, we get
\[
 \big|K_\Omega\big(\text{Tr}_{\partial\Omega}(g_\varepsilon-u_{0,\varepsilon}\cdot\nabla u_{0,\varepsilon})\big)-b\big|
 \leq C_2\|\text{Tr}_{\partial\Omega}(u_{0,\varepsilon}\cdot\nabla u_{0,\varepsilon})\|_{H^{1/2}(\partial\Omega)}
 \leq C(\varepsilon+\varepsilon^\gamma)^2.
\]
Taking $\varepsilon>0$ small enough such that 
\[C(\varepsilon+\varepsilon^\gamma)^2\le \frac{1}{2}|b|,\] 
we have
\[
 \big|K_\Omega\big(\text{Tr}_{\partial\Omega}(g_\varepsilon-u_{0,\varepsilon}\cdot\nabla u_{0,\varepsilon})\big)\big|
 \ge\frac{1}{2}|b|>0.
\]
\end{proof}

Proposition~\ref{prop:data2} provides a family satisfying \eqref{eq:main-data}.
For any such family, the same verification of the hypotheses of Li--Liang \cite[Theorem~1.2]{LL}
applies. Since $\text{Tr}_{\partial\Omega}g_\varepsilon=b$, \eqref{eq:trace-small} implies \eqref{eq:small2} for all sufficiently small $\varepsilon$, with the threshold allowed
to depend on the uniform constant $C_4$ in \eqref{eq:main-data}.
Theorem~\ref{thm:criterion2} and \eqref{eq:energy} now yield Theorem~\ref{thm:main2}.

\section{Non-existence results for full Navier-Stokes system}\label{sec:full}

\subsection{Vacuum dissipation and exterior acceleration}

Suppose $(\rho,u,\theta)$ is a classical solution in \eqref{f:eq:class} on $[0,T]$ ($T>0$), and denote
\[a_0=u_t(0)\in H^1(\R^n),\quad n=2\ \text{or}\ 3.\] 
Since $m\ge4$, $u\in C([0,T];W^{1,\infty}(\R^n))$.
Solving the continuity equation
\[\rho_t+\div(\rho u)=0\]
along characteristics gives
\begin{equation}\label{f:eq:flow}
 \begin{gathered}
 \partial_tX(t,y)=u(t,X(t,y)),\qquad X(0,y)=y,\\
 \rho(t,X(t,y))=\rho_0(y)\exp\left(-\int_0^t\div u(s,X(s,y))ds\right).
 \end{gathered}
\end{equation}
Thus the \emph{gas domain}
\[\{\rho(t,\cdot)>0\}=X(t,\Omega).\]
For any compact subset $K\subset E$ with $\delta_K=\operatorname{dist}(K,\overline\Omega)>0$,
let $M=\sup_{0\le t\le T}\|u(t)\|_{L^\infty}$. Since
\[
 |X(t,y)-y|\le Mt,\qquad
 X(t,\overline\Omega)\subset\{x\in\R^n:\operatorname{dist}(x,\overline\Omega)\le Mt\},
\]
$K$ stays in an open subset of the  \emph{vacuum region} for $0\le t<\tau_K=\min\{T,\delta_K/(2(M+1))\}$,
where $\rho=P=0$ and the temperature equation in \eqref{eq:full} gives
\begin{equation}\label{f:eq:vac}
 \Phi(u)=0\quad\text{in every open subset of \emph{vacuum region} }.
\end{equation}
From \eqref{f:eq:vac}, we have the following lemma on $a_0$ in $E$.

\begin{lemma}\label{f:lem:exterior}
Let $(\rho,u,\theta)$ be a solution in the class \eqref{f:eq:class} with initial data \eqref{f:eq:data},
and set $a_0=u_t(0)\in H^1(\R^n)$. Let $E_\infty$ denote the unbounded connected component
of $E=\R^n\setminus\overline\Omega$. Then the following statements hold.
\begin{enumerate}
\item[(1)] If $\lambda+\frac{2\mu}{n}>0$, then $D(a_0)=0$ in $E$ and $a_0=0$ in $E_\infty$.
\item[(2)] If $n=3$ and $\lambda+\frac{2\mu}{3}=0$, then $\dev D(a_0)=0$ in $E$ and $a_0=0$ in $E_\infty$.
\item[(3)] If $n=2$ and $\lambda+\mu=0$, then $\dev D(a_0)=0$ in $E$.
\end{enumerate}
\end{lemma}

\begin{proof}
Fix a compact set $K\subset E$. For $0<t<\tau_K$, \eqref{f:eq:diss} and \eqref{f:eq:vac} give
\[
 \begin{cases}
 D(u(t))=0,&\lambda+\frac{2\mu}{n}>0,\\
 \dev D(u(t))=0,&\lambda+\frac{2\mu}{n}=0
 \end{cases}
 \quad\text{on }K.
\]
Since $u_0=0$ in $E$, the same identities hold for the difference quotient
$w(t)=(u(t)-u_0)/t$ on $K$. By \eqref{f:eq:class},
\[
 \|w(t)-a_0\|_{H^1(\R^n)}
 \le\sup_{0\le s\le t}\|u_t(s)-u_t(0)\|_{H^1(\R^n)}
 \longrightarrow0\qquad\text{as }t\to0^+.
\]
Passing to the limit in $L^2(K)$ and using the arbitrariness of $K$ gives the corresponding
identity for $a_0$ throughout $E$. This proves (3).

In case (1), the following identity holds in the sense of distributions in $E$:
\[
 \partial_i\partial_j(a_0)_k=\partial_iD(a_0)_{jk}+\partial_jD(a_0)_{ik}-\partial_kD(a_0)_{ij}=0.
\]
Thus $a_0$ is affine on each connected component of $E$.

In case (2), set $v=a_0$ and $q=\div v$. Since $\dev D(v)=0$ in $E$, we have
\[
 \partial_i v_j+\partial_j v_i=\frac{2}{3}q\delta_{ij}.
\]
Using
\[
 2\partial_i\partial_j v_k
 =\partial_i(\partial_j v_k+\partial_k v_j)+\partial_j(\partial_i v_k+\partial_k v_i)-\partial_k(\partial_i v_j+\partial_j v_i),
\]
we obtain
\begin{equation}\label{f:eq:ck}
 \partial_i\partial_j v_k=\frac{1}{3}\big(\delta_{jk}\partial_iq+\delta_{ik}\partial_jq-\delta_{ij}\partial_kq\big).
\end{equation}
Applying $\partial_k$ to \eqref{f:eq:ck} and summing over $k=1,2,3$ gives
\[
 3\partial_i\partial_j q=2\partial_i\partial_j q-\delta_{ij}\Delta q,\qquad
 \partial_i\partial_j q=-\delta_{ij}\Delta q.
\]
Taking the trace in $i,j$ gives $\Delta q=0$, hence $\nabla^2q=0$ in $E$.
Differentiating \eqref{f:eq:ck} once more yields $\nabla^3v=0$ in $E$.
Thus we have on each connected component of $E$, $a_0$ is a polynomial of degree at most 2.

In both cases, $a_0$ is actually a polynomial on the set $E_\infty$. Since $\Omega$ is bounded,
$E_\infty$ contains the complement of a sufficiently large ball. In $E_\infty$, there is no nonzero polynomial
that is square integrable, so 
\[a_0\in L^2(E_\infty)\Rightarrow a_0=0\ \text{in}\ E_\infty.\]
\end{proof}

For the 2D case with $\lambda+\mu=0$, we also need the following lemma.

\begin{lemma}\label{f:lem:planar}
If $n=2$ and $c\in\R^2\setminus\{0\}$ is a constant vector, then there is no $v\in H^1(E;\R^2)$ satisfying $\dev D(v)=0$ in $E$
and $\text{Tr}_{\partial\Omega}v=c$ on $\partial\Omega$.
\end{lemma}

\begin{proof}
Assume that such $v\in H^1(E;\R^2)$ exists, and define
\[
 V(x)=\begin{cases}c,&x\in\Omega,\\ v(x),&x\in E.\end{cases}
\]
Since $\text{Tr}_{\partial\Omega}v=c$, we have $V\in H^1(\R^2;\R^2)$ and
\[
 \partial_j V_i=\mathbf \chi_E\partial_j v_i,\qquad \dev D(V)=0\quad\text{in }\R^2,
\]
that is,
\[
 \partial_1V_1=\partial_2V_2,\qquad \partial_2V_1=-\partial_1V_2.
\]
Hence
\[
 \Delta V_1=\partial_1\partial_2 V_2-\partial_2\partial_1 V_2=0,\qquad
 \Delta V_2=-\partial_1\partial_2 V_1+\partial_2\partial_1 V_1=0\quad\text{in }\R^2.
\]
By the mean-value property of harmonic functions on $B_r(x)$, we have
\[
 |V_i(x)|\le (\pi \sigma^2)^{-1/2}\|V_i\|_{L^2(B_r(x))}\le Cr^{-1}\|V_i\|_{L^2(\R^2)}\longrightarrow 0
\]
as $\sigma\rightarrow\infty$. Therefore $V\equiv 0$, contradicting $V=c\ne0$ in $\Omega$.
\end{proof}

\subsection{Interior acceleration trace on the boundary }

Similar to Section~\ref{sec:profiles}, since for any $\beta>0$ and $N\ge0$ we have
\[
 \lim_{s\rightarrow 0^+}s^{-N}e^{-\beta/s^2}=0,
\]
the initial fields $\rho_0$, $u_0$, $\theta_0$ in \eqref{f:eq:data} as well as $\rho_0^\alpha$ ($\alpha>0$)
all lie in $C_c^\infty(\R^n)$. Inside $\Omega$, using $R=c_v(\gamma-1)$ and $\theta_0=\Theta\rho_0^{\gamma-1}$, we have
\[
 \begin{aligned}
 s_0&=c_v\log\theta_0-R\log\rho_0+s_\ast\\
 &=c_v\log\Theta+\big(c_v(\gamma-1)-R\big)\log\rho_0+s_\ast=c_v\log\Theta+s_\ast.
 \end{aligned}
\]
Next, write $u_0=\varepsilon f(d)b$ in $\Omega$ with $f(d)=d^6\rho_0=a d^6 e^{-1/d^2}$. From $\rho_0'(d)=2d^{-3}\rho_0(d)$,
direct calculation gives
\begin{equation}\label{f:eq:fderivatives}
 \begin{gathered}
 \frac{f'(d)}{\rho_0(d)}=2d^3+6d^5,\\
 \frac{f''(d)}{\rho_0(d)}=2d^{-3}(2d^3+6d^5)+(6d^2+30d^4)=4+18d^2+30d^4,
 \end{gathered}
\end{equation}
so 
$$f'(d)/\rho_0(d)\rightarrow 0\,\,\, \text{and}\,\,\, f''(d)/\rho_0(d)\rightarrow 4$$
as $d\rightarrow 0^+$.

Suppose $(\rho,u,\theta)$ is a solution of \eqref{eq:full}--\eqref{initial_full} in the class \eqref{f:eq:class}.
Since $m\ge4$, as $t\rightarrow 0^+$ we have
\[
 \begin{gathered}
 \rho(t)\longrightarrow\rho_0\ \text{in }L^\infty(\R^n),\\
 u_t(t)\longrightarrow a_0\ \text{in }L^2(\R^n),\\
 L u(t)\longrightarrow L u_0\ \text{in }L^2(\R^n),\\
 \rho(t)u(t)\cdot\nabla u(t)\longrightarrow\rho_0 u_0\cdot\nabla u_0\ \text{in }L^2(\R^n),\\
 \nabla P(t)=\nabla(R\rho(t)\theta(t))\longrightarrow\nabla P_0\ \text{in }L^2(\R^n),
 \end{gathered}
\]
where $P_0=R\rho_0\theta_0=R\Theta\rho_0^\gamma$. Passing to the limit $t\rightarrow 0^+$ in the momentum equation gives
\[
 \rho_0(a_0+u_0\cdot\nabla u_0)+L u_0+\nabla P_0=0\quad\text{in }\R^n.
\]
Dividing by $\rho_0>0$ in $\Omega$, we obtain
\begin{equation}\label{f:eq:a0}
 a_0=-\frac{L u_0+\nabla P_0}{\rho_0}-u_0\cdot\nabla u_0\quad\text{in }\Omega.
\end{equation}
Let us examine the boundary behavior of each term on the right-hand side of \eqref{f:eq:a0}. First, we have
\begin{equation}\label{f:eq:pressure}
 \frac{\nabla P_0}{\rho_0}=R\Theta\gamma\rho_0^{\gamma-2}\nabla\rho_0=2R\Theta\gamma\rho_0^{\gamma-1}d^{-3}\nabla d,
\end{equation}
which extends smoothly to $\overline\Omega$ and vanishes on $\partial\Omega$, as does $u_0\cdot\nabla u_0$.
For the viscosity quotient $-\rho_0^{-1}L u_0$, applying the chain rule to $u_0=\varepsilon f(d)b$ gives
\[
 \begin{aligned}
 \Delta(f(d)b)&=\big(f''(d)|\nabla d|^2+f'(d)\Delta d\big)b,\\
 \nabla\div(f(d)b)&=f''(d)(b\cdot\nabla d)\nabla d+f'(d)(\nabla^2d)b,
 \end{aligned}
\]
and hence by \eqref{eq:lame},
\begin{align}
 -\frac{L u_0}{\rho_0}={}&\varepsilon\frac{f''(d)}{\rho_0(d)}\big[\mu|\nabla d|^2b+(\lambda+\mu)(b\cdot\nabla d)\nabla d\big]\nonumber\\
 &+\varepsilon\frac{f'(d)}{\rho_0(d)}\big[\mu(\Delta d)b+(\lambda+\mu)(\nabla^2d)b\big].\label{f:eq:Lu}
\end{align}
By \eqref{f:eq:fderivatives}, the right-hand side of \eqref{f:eq:a0} belongs to $C^\infty(\overline\Omega;\R^n)$.
Recalling that $\nabla d=-\vec{n}$ and $|\nabla d|=1$ on $\partial\Omega$, we pass to $\partial\Omega$ in \eqref{f:eq:a0}--\eqref{f:eq:Lu} to find the interior Sobolev trace
\begin{equation}\label{f:eq:trace}
 \text{Tr}_{\mathrm{in}}a_0=4\varepsilon\big[\mu b+(\lambda+\mu)(b\cdot\vec{n})\vec{n}\big]\quad\text{on }\partial\Omega.
\end{equation}
Note from \eqref{eq:parameters} that $\lambda+\mu\ge 0$ and $\lambda+3\mu\ge 2\mu>0$ for $n=2,3$. Direct calculation gives
\[
 \big|\mu b+(\lambda+\mu)(b\cdot\vec{n})\vec{n}\big|^2
 =\mu^2|b|^2+(\lambda+\mu)(\lambda+3\mu)(b\cdot\vec{n})^2\ge\mu^2|b|^2>0,
\]
and hence 
\[|\text{Tr}_{\mathrm{in}}a_0|\ge 4|\varepsilon|\mu|b|>0~   ~~~~~\text{on}~~ \partial\Omega.\]

Since $a_0\in H^1(\R^n)$, we have 
\[\text{Tr}_{\mathrm{ex}}a_0=\text{Tr}_{\mathrm{in}}a_0~\text{ in }~H^{1/2}(\partial\Omega).\]
If $\lambda+\frac{2\mu}{n}>0$, or if $n=3$ and $\lambda+\frac{2\mu}{3}=0$, then
Lemma~\ref{f:lem:exterior} gives $a_0=0$ in $E_\infty$. Hence both traces vanish on
$\partial E_\infty\subset\partial\Omega$, contradicting \eqref{f:eq:trace} on this portion of the boundary.
In the remaining case $n=2$ and $\lambda+\mu=0$,
\eqref{f:eq:trace} becomes
\[
 \text{Tr}_{\mathrm{ex}}a_0=\text{Tr}_{\mathrm{in}}a_0=4\varepsilon\mu b\ne0\quad\text{on }\partial\Omega,
\]
while Lemma~\ref{f:lem:exterior} gives $\dev D(a_0)=0$ in $E$, contradicting Lemma~\ref{f:lem:planar}.

\subsection{Verification of weighted compatibility and small initial energy}

It remains to check \eqref{f:eq:weighted} and the energy bound as $a\rightarrow 0^+$. On $\overline\Omega$, set
\[
 \begin{gathered} G=\varepsilon(2d^3+6d^5)b\otimes\nabla d,\qquad H=-\frac{L u_0}{\rho_0},\qquad Q=2\mu\left|\frac{G+G^{\mathsf T}}{2}\right|^2+\lambda(\operatorname{tr}G)^2,
 \end{gathered}
\]
where $G,H,Q\in C^\infty(\overline\Omega)$ by \eqref{f:eq:Lu}. Since $\nabla u_0=\rho_0 G$ in $\Omega$, we have
\[
 \div u_0=\rho_0\operatorname{tr}G,\qquad \Phi(u_0)=\rho_0^2 Q.
\]
Together with \eqref{f:eq:pressure}, we get that
\begin{align*}
 \frac{L u_0}{\sqrt{\rho_0}}&=-\sqrt{\rho_0}H,&
 \frac{\nabla P_0}{\sqrt{\rho_0}}&=2R\Theta\gamma\rho_0^{\gamma-1/2}d^{-3}\nabla d,\\
 \frac{\Phi(u_0)}{\sqrt{\rho_0}}&=\rho_0^{3/2}Q,&
 \frac{P_0\div u_0}{\sqrt{\rho_0}}&=R\Theta\rho_0^{\gamma+1/2}\operatorname{tr}G,
\end{align*}
in $\Omega$. Since $\gamma>1$ and $\rho_0=a e^{-1/d^2}$, defining
\[ 
 g_1=-\sqrt{\rho_0}H+2R\Theta\gamma\rho_0^{\gamma-1/2}d^{-3}\nabla d,\qquad g_2=R\Theta\rho_0^{\gamma+1/2}\operatorname{tr}G-\rho_0^{3/2}Q,\qquad\text{in}~~\Omega
\]
 and $g_1=g_2=0$ outside $\Omega$, we see that $g_1,g_2\in C_c^\infty(\R^n)$ satisfy \eqref{f:eq:weighted}.
Similarly, the initial time derivatives in $\Omega$,
\[
 \begin{aligned}
 -\div(\rho_0 u_0)&=-\varepsilon\rho_0^2(4d^3+6d^5)(b\cdot\nabla d),\\
 \frac{\Phi(u_0)-P_0\div u_0}{c_v\rho_0}-u_0\cdot\nabla\theta_0
 &=\frac{\rho_0 Q-R\Theta\rho_0^\gamma\operatorname{tr}G}{c_v}
   -2\varepsilon\Theta(\gamma-1)d^3\rho_0^\gamma(b\cdot\nabla d),
 \end{aligned}
\]
also extend smoothly by zero outside $\Omega$.

Finally, letting $\psi=e^{-1/d^2}\mathbf \chi_\Omega\in C_c^\infty(\R^n)$ and keeping $\Omega,d,\Theta,\varepsilon,b$ fixed
while varying $a>0$, we have
\[
 \rho_0=a\psi,\qquad u_0=a\varepsilon d^6\psi b,\qquad \theta_0=\Theta a^{\gamma-1}\psi^{\gamma-1},
\]
 for each integer $k\ge0$, it holds
\begin{equation}\label{f:eq:small}
 \|\rho_0\|_{H^k(\R^n)}=O(a),\qquad \|u_0\|_{H^k(\R^n)}=O(a),\qquad \|\theta_0\|_{H^k(\R^n)}=O(a^{\gamma-1})
 \quad\text{as }a\rightarrow 0^+.
\end{equation}
Consequently, the initial physical energy satisfies
\begin{equation}\label{f:eq:energy}
 \begin{aligned}
 E_0&=\int_{\R^n}\left(\frac12\rho_0|u_0|^2+c_v\rho_0\theta_0\right)dx\\
 &=\frac{\varepsilon^2|b|^2}{2}a^3\int_\Omega d^{12}\psi^3 dx+c_v\Theta a^\gamma\int_\Omega\psi^\gamma dx
 =O(a^3)+O(a^\gamma)\longrightarrow0
 \end{aligned}
\end{equation}
as $a\rightarrow 0^+$, while $s_0$ and \eqref{f:eq:trace} do not depend on $a$. This proves Theorem~\ref{thm:mainfull}.

\section{Further Comments}\label{sec:scope}

In this section, we give some remarks comparing the three cases in Theorems~\ref{thm:main3}--\ref{thm:mainfull}
and their relation to finite-time blow-up results.

\subsection{Exterior behavior in 2D and 3D}\label{dif}

For the isentropic equations with constant boundary value $b\in\R^n\setminus\{0\}$, when $n=3$ we have
\[
 H_3[b]\in L^6(E),\qquad \|\nabla H_3[b]\|_{L^2(E)}>0,\qquad \mathcal Q_R(H_3[b])=\mathcal Q(H_3[b])\ne0,
\]
while when $n=2$ we have
\[
 H_2[b]\equiv b,\qquad \nabla H_2[b]=0\ \text{in }E,\qquad K_\Omega(b)=b.
\]
In addition, constructing $u_{0,\varepsilon}$ by Lemma~\ref{lem:fourier} requires $f_\varepsilon$ satisfying \eqref{moment}.

Recall the viscous stress tensor of $v$ 
\[
 \mathbb S(v)=\mu(\nabla v+\nabla v^{\mathsf T})+\lambda(\div v)I,
\]
the momentum equation gives
\[L v=-\div\mathbb S(v).\]
If $\supp(L v)\subset B_R$ and $\chi\in C_c^\infty(\R^3)$ equals $1$ near $\overline{B_R}$,
then for any $c\in\R^3$,
\[
 c\cdot\mathcal Q(v)=B(v,\chi c)=\int_{\R^3}\mathbb S(v):\nabla(\chi c)dx.
\]
After integration by parts on $B_S\setminus\overline{B_R}$ and using $\div\mathbb S(v)=0$ in $B_R^c$, we obtain
\begin{equation}\label{eq:force}
 \int_{\partial B_R}\mathbb S(v)\vec{n_1} dS=-\mathcal Q(v),
\end{equation}
where $\vec{n_1}$ denotes the normal outward unit to $\partial B_R$. For solutions $(\rho,u)$ constructed in Cho-Kim \cite{CK},
we have
\[
 u_t\in L^\infty(0,T;D^1_0(\R^3)),\qquad \mathcal Q(u(t))=t q_0+o(t),
\]
which gives $u(x,t)\notin L^2(\R^3)$ for small $t>0$ by Lemma~\ref{lem:flux3}. For solutions $(\rho,u)$ constructed in Li-Liang \cite{LL}, the time-derivative bounds are
\[
 \sqrt\rho u_t\in L^\infty(0,T;L^2(\R^2)),\qquad
 \nabla u_t\in L^2(0,T;L^2(\R^2)),\qquad
 \sqrt t\nabla u_t\in L^\infty(0,T;L^2(\R^2)).
\]
The time-weighted estimate alone does not provide a uniform bound for
$\|\nabla u_t(\cdot, t)\|_{L^2(\R^2)}$ as $t\to0^+$. The obstruction in Theorem~\ref{thm:main2}
concerns the existence of an initial velocity derivative in $H^1(\R^2)$.

\subsection{Relation to finite-time blow-up}\label{ftbu}

For the full system \eqref{eq:full} with $\kappa=0$, we denote 
\[D_t=\partial_t+u\cdot\nabla.\] 
From 
\[P=R\rho\theta,\qquad R/c_v=\gamma-1,\]
we have
\[
 D_t P=R\theta D_t\rho+R\rho D_t\theta=-P\div u+\frac{R}{c_v}\big(\Phi(u)-P\div u\big),
\]
that is,
\begin{equation}\label{eq:pressure-system}
 P_t+u\cdot\nabla P+\gamma P\div u=(\gamma-1)\Phi(u).
\end{equation}
Similarly, computing the material derivative of $\theta\rho^{1-\gamma}$ inside the \emph{gas domain} yields
\begin{equation}\label{eq:entropy}
 D_t(\theta\rho^{1-\gamma})
 =\frac{\Phi(u)-P\div u}{c_v\rho^\gamma}+(\gamma-1)\theta\rho^{1-\gamma}\div u
 =\frac{\Phi(u)}{c_v\rho^\gamma}.
\end{equation}
Note that Theorem~\ref{thm:mainfull} only assumes constant entropy at $t=0$, while $\theta\in C([0,T];H^m(\R^n))$ ($m\ge4$)
implies $\Phi(u)=0$ in vacuum.

\begin{rmk}
Note that Theorem~\ref{thm:mainfull} gives a necessary condition on initial data for local existence in \eqref{f:eq:class}.
If we take 
\[\rho_0=a e^{-1/d^2}\mathbf \chi_\Omega,\quad\theta_0=\Theta\rho_0^{\gamma-1},\quad u_0=0,\]
then in $\Omega$ we have
\[
 u_t(x,0)=-\frac{\nabla P_0}{\rho_0}=-\frac{R\Theta\gamma}{\gamma-1}\nabla(\rho_0^{\gamma-1}),
\]
which extends smoothly by zero outside $\Omega$, so no contradiction arises from $u_t(0)\in H^1(\R^n)$.
\end{rmk}

Finally, we recall the finite-time blow-up result of Xin \cite{Xin98} and Xin-Yan \cite{XY} for the full system
in the case $\theta\ge0$. Let $(\rho,u,\theta)$ be a smooth solution decaying at far-field with compactly supported $\rho_0$, and we set
\[
 I(t)=\int_{\R^n}\rho|x|^2 dx,\qquad K(t)=\frac12\int_{\R^n}\rho|u|^2 dx,\qquad U(t)=c_v\int_{\R^n}\rho\theta dx.
\]
Assume that $2\mu+n\lambda>0$. Let $E_\infty(t)$ be the unbounded connected part
of $\R^n\setminus\supp_x\rho$. In the set $E_\infty(t)$, the temperature equation gives $\Phi(u)=0$,
therefore we have $D(u)=0$. Thus $u(t,\cdot)$ is a rigid motion on $E_\infty(t)$ and vanishes at infinity. Since $X(t,\cdot)$ is a homeomorphism of $\R^n$, \eqref{f:eq:flow} yields
\[X(t,E_\infty(0))=E_\infty(t).\]
Then for every $y\in E_\infty(0)$, we have
\[\partial_t X(t,y)=u(t,X(t,y))=0,\] 
so $X(t,y)=y$.
Choosing $R_1$ such that $\supp\rho_0\subset B_{R_1}$, we conclude that
\[\supp_x\rho(t)\cup\supp_x u(t)\subset\overline{B_{R_1}}\]
throughout the lifespan of the solution.
Integrating the momentum and temperature equations gives
\[
 K'(t)=\int_{\R^n}\big(P\div u-\Phi(u)\big)dx,\qquad
 U'(t)=\int_{\R^n}\big(\Phi(u)-P\div u\big)dx,
\]
so $K(t)+U(t)=E_0>0$. Testing the continuity equation with $|x|^2$ and the momentum equation with $2x$, we obtain that
\[
 \begin{aligned}
 I'(t)&=2\int_{\R^n}\rho u\cdot x dx,\\
 I''(t)&=2\int_{\R^n}\rho|u|^2 dx+2n\int_{\R^n}P dx-2\int_{\R^n}\operatorname{tr}\mathbb S(u)dx,
 \end{aligned}
\]
where
\[
 \int_{\R^n}\operatorname{tr}\mathbb S(u)dx=(2\mu+n\lambda)\int_{\R^n}\div u dx=0
\]
since $\supp u(t)\subset\overline{B_{R_1}}$. Using 
$$\int_{\R^n}P dx=(\gamma-1)U(t),$$
we have
\begin{equation}\label{eq:virial}
 I''(t)=4K(t)+2n(\gamma-1)U(t)\ge\min\{4,2n(\gamma-1)\}E_0>0.
\end{equation}
Integrating \eqref{eq:virial} twice in $t$ gives
\[
 I(0)+I'(0)t+\frac12\min\{4,2n(\gamma-1)\}E_0 t^2\leq I(t)\leq R_1^2\int_{\R^n}\rho(t,x)dx=M R_1^2,
\]
which yields an upper bound on the lifespan $T$, whereas Theorems~\ref{thm:main3}--\ref{thm:mainfull} show non-existence
from $t=0$ in inhomogeneous Sobolev spaces even for arbitrarily small initial energy.

\medskip
\noindent\textbf{Acknowledgement.}
L.L. Du is supported by National Natural Science Foundation of China under Grants 12125102, 12526202, 12671245, 12631009. J.X. Li is supported by the National Natural Science Foundation of China (No. 12601413). B.Q. L\"u is supported by the National Natural Science Foundation of China (No.12371219),  and the Double-Thousand Plan of Jiangxi Province (No. jxsq2023201115).
    
\medskip
\noindent\textbf{Conflict of interest.}
All authors declare that they have no conflicts of interest.

\medskip
\noindent\textbf{AI Declaration.}
OpenAI's GPT was used to assist with language editing, citation checks, 
and the mathematical revision of the manuscript. The authors take full responsibility for
the mathematical content and the final manuscript.


\begin{thebibliography}{99}
\bibitem{CCK}
Y. Cho, H.J. Choe, and H. Kim,
Unique solvability of the initial boundary value problems for
compressible viscous fluids,
J. Math. Pures Appl. (9) \textbf{83} (2004), 243--275.

\bibitem{CK}
Y. Cho and H. Kim,
On classical solutions of the compressible Navier--Stokes
equations with nonnegative initial densities,
Manuscripta Math. \textbf{120} (2006), 91--129.

\bibitem{F}
E. Feireisl, On the motion of a viscous, compressible, and heat conducting fluid, Indiana Univ. Math. J., \textbf{53} (2004), 1705--1738.
  

\bibitem{H1}
D. Hoff, Global solutions of the Navier-Stokes equations for multidimensional compressible flow with discontinuous initial data, J. Differ. Eqs. \textbf{120} (1995),  215--254.

\bibitem{H2}
D. Hoff, Discontinuous solutions of the Navier-Stokes equations for multidimensional flows of
heat-conducting fluids, Arch. Rational Mech. Anal. \textbf{139} (1997),  303--354.

\bibitem{HPZ}
G.Y. Hong, H.Y. Peng, and C.J. Zhu, Global renormalized finite-energy weak solutions to the three-dimensional compressible Navier-Stokes system on tori for $\gamma>4/3$, arXiv:2611.25843 (2026).

\bibitem{HLX}
X.D. Huang, J. Li, and Z.P.  Xin,
Global well-posedness of classical solutions with large
oscillations and vacuum to the 3D isentropic
compressible Navier--Stokes equations,
Comm. Pure Appl. Math. \textbf{65} (2012), 549--585.



\bibitem{JWX}
Q.S. Jiu, Y.X. Wang, and Z.P. Xin,
Remarks on blow-up of smooth solutions to the compressible
fluid with constant and degenerate viscosities,
J. Differential Equations \textbf{259} (2015), 2981--3003. 
  


\bibitem{LWX}
H.L. Li, Y.X. Wang, and Z.P. Xin,
Non-existence of classical solutions with finite energy to
the Cauchy problem of the compressible Navier--Stokes equations,
Arch. Ration. Mech. Anal. \textbf{232} (2019), 557--590.

\bibitem{LL}
J. Li and Z.L. Liang,
On local classical solutions to the Cauchy problem of the
2D isentropic compressible Navier--Stokes equations
with vacuum,
J. Math. Pures Appl. \textbf{102} (2014), 640--671.

\bibitem{LX1}
J. Li and Z. P. Xin, Global well-posedness and large time asymptotic behavior of classical solutions
to the compressible Navier–Stokes equations with vacuum, Annals of PDE, \textbf{5} (2019), 1--37. 

\bibitem{L}
P.-L. Lions, Mathematical topics in fluid mechanics: volume 2: compressible models, vol. 2,
Oxford University Press, 1996.

\bibitem{LZ}
Y.L. Liu and P. Zhang, Compactness from fractional momentum bounds and weak solutions of the compressible Navier-Stokes equations, arXiv:2611.27830 (2026).

\bibitem{MN}
A. Matsumura and T. Nishida, The initial value problem for the equations of motion of viscous and heat-conductive gases, J. Math. Kyoto Univ. \textbf{20} (1980), 67--104.

\bibitem{Merle2022}
F. Merle, P. Raphaël, I. Rodnianski, and J. Szeftel, On the implosion of a compressible fluid II: Singularity formation. Ann. of Math. (2) \textbf{196} (2022), no.2, 779--889.

\bibitem{JN}
J. Nash, Le probl{\`e}me de Cauchy pour les {\'e}quations diff{\'e}rentielles d'un fluide g{\'e}n{\'e}ral, Bull. Soc. Math. France. \textbf{90} (1962), 487--497.

\bibitem{SS}
R. Salvi and I. Straskraba, Global existence for viscous compressible fluids and their behavior
as t $\rightarrow\infty$, J. Fac. Sci. Univ. Tokyo Sect. IA Math. \textbf{40} (1993), 17--51

\bibitem{JS}
J. Serrin, On the uniqueness of compressible fluid motions, Arch. Rational Mech. Anal. \textbf{3}
(1959), 271--288.

\bibitem{SWWZ}
F. Shao, D.Y. Wei, S.M. Wang, and Z.F. Zhang, Blow-up of the 3-D compressible Navier-Stokes equations for monatomic gases, arXiv:2501.15701 (2025). 

\bibitem{AT}
A. Tani, On the first initial-boundary value problem of compressible viscous fluid motion, Publ. Res. Inst. Math. Sci. Kyoto Univ. \textbf{13} (1977),  193--253.

\bibitem{WYZ}
G.C. Wu, L. Yao, and Y.H. Zhang,
Non-existence of strong solutions to the 2D
radially symmetric compressible Navier--Stokes equations,
Proc. Amer. Math. Soc. \textbf{153} (2025), 2491--2499. 


\bibitem{Xin98}
Z.P. Xin,
Blowup of smooth solutions to the compressible Navier-Stokes
equation with compact density,
Comm. Pure Appl. Math. \textbf{51} (1998), 229--240. 

\bibitem{XY}
Z.P. Xin and W. Yan,
On blowup of classical solutions to the compressible Navier--Stokes equations,
Comm. Math. Phys. \textbf{321} (2013), 529--541.    


\end{thebibliography}
\end{document}